\documentclass[11pt]{amsart}
\usepackage{amsmath,amssymb,amsthm}
\usepackage[margin=2.8cm]{geometry}
\usepackage{hyperref}
\usepackage{xcolor}

\numberwithin{equation}{section}

\newtheorem{theorem}{Theorem}[section]
\newtheorem{proposition}[theorem]{Proposition}
\newtheorem{lemma}[theorem]{Lemma}

\theoremstyle{definition}
\newtheorem{definition}[theorem]{Definition}
\theoremstyle{remark}
\newtheorem{remark}[theorem]{Remark}

\newcommand{\R}{\mathbb{R}}

\newcommand{\dist}{\operatorname{dist}}
\newcommand{\diam}{\operatorname{diam}}
\newcommand{\artanh}{\operatorname{artanh}}
\newcommand{\dH}{d_{\mathcal H}}

\newcommand{\cE}{\mathcal{E}}

\newcommand{\cI}{\mathcal{I}}

\renewcommand{\d}{\textup{d}}

\title[Packing of Soft Materials]{On the Optimal Packing of Soft Materials}

\author{Lorenzo D'Arca}
\address{Scuola Internazionale Superiore di Studi Avanzati (SISSA),
via Bonomea 265, 34136 Trieste, Italy}
\email{ldarca@sissa.it}

\author{Eugenio Montefusco}
\address{Dipartimento di Matematica, Sapienza Universit\`a di Roma,
piazzale Aldo Moro 5, 00185 Roma, Italy}
\email{eugenio.montefusco@uniroma1.it}

\author{Emanuele Spadaro}
\address{Dipartimento di Matematica, Sapienza Universit\`a di Roma,
piazzale Aldo Moro 5, 00185 Roma, Italy}
\email{emanuele.spadaro@uniroma1.it}

\date{\today}

\begin{document}

\begin{abstract}
We study a variational model introduced by Jao, Promislow and Sottile 
for the dense packing of soft, deformable particles (e.g., star polymers).
We observe that minimizing this energy is equivalent to
maximizing the singular integral $\int_\Omega \dist(y,X)^{-1}\,\d y$ over 
the configurations $X$ of centers, which places the model within a class 
of optimal quantization problems with kernels that decrease and diverge 
at the origin, in contrast with the classical theory of centroidal Voronoi
tessellations.
We prove a sharp inequality and stability estimates for minimizers, 
with consequences on the exact and the almost exact crystallization 
of such system. \\
\noindent{\sc ams-subject.} primary: 52C15, 49Q10, secondary: 52C20, 
52A40, 74E15, 82D25.\\
\noindent{\sc keywords:} Soft Packing, Hookean-Voronoi Energy,
Energy Ground State, Defects. 
\end{abstract}

\maketitle

\section{Introduction}

\subsection{Soft packings and the Hookean--Voronoi energy}

Space-filling arrangements of soft objects, which would be spherical if
unconstrained, appear in a variety of self-assembled materials. Sphere-forming
diblock copolymers organize into micellar phases whose domains, once
compressed, fill space, and the competition between the preference for round
domains and the constraint of filling space gives rise to a rich phase
behavior, including Frank--Kasper phases and dodecagonal quasicrystalline
approximants
\cite{LeeBeumleBates_S2010,LeeLeightonBates_PNAS2014,ReddyBuckleyAroraBatesDorfmanGrason_PNAS2018,Dorfman_M2021}.
Geometric descriptions of these phases, in which each micelle is identified
with a cell of a Voronoi-type partition and the free energy is expressed
through geometric quantities of the cells, go back to
\cite{ZiherlKamien_JPCB2001,GrasonDiDonnaKamien_PRL2003,Grason_PR2006}.
Their mathematical content is related to classical problems of optimal
partitioning, such as the honeycomb conjecture \cite{Hales_DCG2001} and
Kelvin's problem \cite{WeairePhelan_PML1994,KusnerSullivan_1996}. In two
dimensions, energies depending on the geometry of Voronoi cells are also used
in vertex models of confluent biological tissues
\cite{BiLopezSchwarzManning_NP2015,BiYangMarchettiManning_PRX2016}.

Miktoarm star polymers, which consist of a central core with arms radiating
out of it, provide a particularly clean instance of this problem: each
particle is a single molecule, so that mass exchange between domains is ruled
out, and in a good solvent each star forms a soft ball of a prescribed radius.
When $m$ such stars are confined to a region whose area is smaller than the
total area of the unconstrained balls, the stars are compressed and roughly
fill the Voronoi cells of their cores.

Motivated by this picture, Jao,
Promislow and Sottile \cite{JaoPromislowSottile_PD2023} introduced the
\emph{Hookean--Voronoi energy}. Given a configuration $X=\{x_1,\dots,x_m\}$ of
distinct points in a planar domain $\Omega$, let $V_1,\dots,V_m$ be the
associated Voronoi cells and, for $\theta\in[0,2\pi)$, let $r_i(\theta)$ be
the distance from $x_i$ to $\partial V_i$ in the direction $\theta$. Modeling
each arm of the star as a Hookean spring with rest length $r_*>0$, the energy
of the configuration is
\begin{equation}\label{e:JPS}
\cE(X) = \sum_{i=1}^m\int_0^{2\pi} \big(r_i(\theta)-r_*\big)^2\,\d \theta .
\end{equation}
In \cite{JaoPromislowSottile_PD2023} the energy is studied in periodic
rectangles. The authors characterize its critical points (each site lies at
the \emph{max-center} of its cell, namely the point maximizing the mean
radius), construct families of ordered equilibria, identify the sharp
conditions on the number of sites and on the aspect ratio under which the
torus admits a regular hexagonal tessellation, and prove that the energy per
site is always bounded below by that of the regular hexagon of unit area.
Their numerical simulations, however, reveal a striking form of frustration:
for large $m$, gradient flows started from random data almost never reach
ordered states, but converge to disordered equilibria whose number of defects
grows linearly with $m$ and whose energy per site stays well above the
hexagonal value.

This leaves open a basic question, which is the starting point of the present
paper: are the \emph{ground states} of \eqref{e:JPS} ordered, and in which
sense, when the domain is not a torus compatible with the hexagonal lattice,
and when $m$ is large? We give a positive and quantitative answer for a large
class of bounded domains, including all convex ones.

\subsection*{Overview of the results}
Before entering into details, we summarize the content of the paper in
informal terms; precise statements are given in
Section~\ref{ss:main-results} below.

\smallskip

\noindent\emph{A reformulation.} The Hookean--Voronoi energy is an affine
function of the singular integral $\cI(X)=\int_\Omega\dist(y,X)^{-1}\d y$,
so that ground states are the configurations of $m$ points that maximize
$\cI$. This puts the problem in the framework of optimal quantization, with
the difference that the kernel $t\mapsto 1/t$ is decreasing and singular at
the origin. The same reformulation holds for nonlinear spring laws, with
$1/t$ replaced by a decreasing kernel $g(t)$ (Section~\ref{s:model}).

\smallskip

\noindent\emph{A sharp inequality for polygons.} Among all convex $k$-gons of
given area and all choices of the center, the integral of the inverse
distance from the center is maximized exactly by the regular $k$-gon with its
center, and the maximal value is a concave increasing function of $k$
(Section~\ref{s:polygon}). Combined with Euler's formula, this yields a sharp
lower bound for the energy per site, whose equality case is the perfect
hexagonal tessellation (\emph{exact crystallization}).

\smallskip

\noindent\emph{Energy and structure of ground states.} In general bounded
domains the hexagonal tessellation is not available, but we show that the
minimal energy agrees with the hexagonal one up to an error of the order of
the boundary layer (Section~\ref{s:minimizers}). Minimizers are uniformly
spread at the scale $m^{-1/2}$, and all but $O(\sqrt m)$ of their cells are
hexagons.

\smallskip

\noindent\emph{Asymptotic crystallization.} Finally, all but $O(\sqrt m)$
cells of a minimizer are, after rescaling, close to a regular hexagon of the
correct size (Section~\ref{s:crystal}). Since $O(\sqrt m)$ is the number of
cells along the boundary, ground states are ordered up to a vanishing
fraction of defects, in contrast with the disordered states reached by
gradient flows.

\smallskip

\noindent\emph{General kernels.} The asymptotic results extend to the
nonlinear spring laws whose kernel has the same singularity at the origin,
$g(t)=a/t+g_0(t)$ with $g_0$ Lipschitz, and the exact crystallization bound
holds for every decreasing kernel (Section~\ref{s:general}). Finally, the
asymptotic results also hold, with the natural changes in the scaling, for
the more singular kernels $s^{-\alpha}$, $0<\alpha<2$
(Section~\ref{s:alpha}).

\subsection{Reformulation as a singular quantization problem}

Our analysis starts from an elementary observation. Writing the area of a
cell and the integral of the inverse distance from its site in polar
coordinates,
\[
|V_i| = \frac12\int_0^{2\pi} r_i(\theta)^2\,\d\theta,
\qquad
\int_{V_i}\frac{\d y}{|y-x_i|} = \int_0^{2\pi} r_i(\theta)\,\d\theta,
\]
and expanding the square in \eqref{e:JPS}, one finds
\begin{equation}\label{e:reformulation}
\cE(X) = 2|\Omega| + 2\pi m\, r_*^2 - 2 r_*\, \cI(X),
\qquad
\cI(X) := \int_\Omega \frac{\d y}{\dist(y,X)} .
\end{equation}
Hence, for fixed $\Omega$ and $m$, minimizing $\cE$ is equivalent to
maximizing $\cI$, and the minimizers do not depend on the rest length $r_*$.
It is convenient to fix $r_*=r_{\Omega,m}:=(|\Omega|/(\pi m))^{1/2}$, the
radius for which $m$ disks of radius $r_*$ have total area $|\Omega|$; in this
normalization $\cE(X)=4|\Omega|-2r_{\Omega,m}\cI(X)$, and $\cE$ would vanish
only if all cells were disks of radius $r_*$ centered at their sites. The
minimal energy is therefore a measure of the geometric frustration of the
packing.

Two further remarks on \eqref{e:reformulation} are in order. First, the
Voronoi structure need not be postulated: if the energy of an arbitrary
partition $\{C_i\}$ of $\Omega$ with respect to a configuration
$X=\{x_1, \ldots, x_m\}$ is defined through the right-hand side of
\eqref{e:reformulation}, then for every choice of the centers the energy is
minimized by the Voronoi partition, since
\[
\sum_{i=1}^m \int_{C_i} \frac{\d y}{|y-x_i|}  \leq \int_\Omega \frac{\d y}{\dist(y,X)}.
\]
Second,
\eqref{e:reformulation} is a special case of a general identity. If the arms
obey a nonlinear law with energy density $\Phi\in C^1([0,\infty))$, polar
coordinates give
\[
\int_0^{2\pi}\Phi\big(r_i(\theta)\big)\,\d\theta
=2\pi\Phi(0)+\int_{V_i}\frac{\Phi'(|y-x_i|)}{|y-x_i|}\,\d y .
\]
Writing $g(s):=2c-\Phi'(s)/s$ for an arbitrary constant $c$, we obtain
\[
\sum_{i=1}^m\int_0^{2\pi}\Phi\big(r_i(\theta)\big)\,\d\theta
=2\pi m\,\Phi(0)+2c\,|\Omega|-\int_\Omega g\big(\dist(y,X)\big)\,\d y .
\]
The Hookean case $\Phi(r)=(r-r_*)^2$ corresponds to $c=1$ and
$g(s)=2r_*/s$. The Voronoi partition is selected by the energy when $g$ is
nonincreasing, that is, when $\Phi'(s)/s$ is nondecreasing. Moreover, if
the arms exert a finite outward force at full compression, $\Phi'(0)<0$,
then $g(s)\sim-\Phi'(0)/s$ as $s\to0$. The singularity $1/s$ of the Hookean
model is therefore generic, and stronger singularities correspond to a
divergent repulsion $\Phi'(r)\to-\infty$ as $r\to0$ (see
Section~\ref{ss:springs}). In Section~\ref{s:general} we show that the
results of this paper are robust with respect to this generalization.

\subsection{Comparison with centroidal Voronoi tessellations}

Written in this form, the problem is a relative of optimal quantization and
of centroidal Voronoi tessellations (CVT), where one minimizes
\[
\mathcal F(X)=\int_\Omega \dist^2(y,X)\,\d y ,
\]
and critical points are configurations in which every site is the centroid of
its Voronoi cell \cite{DuFaberGunzburger_SR1999}.
For the CVT energy, and more
generally for $\int_\Omega f(\dist(y,X))\,\d y$ with $f$ nondecreasing,
L.~Fejes T\'oth's inequality on sums of moments
\cite{FejesToth_1953,Gruber_AM1999} gives, in convex polygons with at most
six sides, a lower bound in terms of regular hexagons, which is attained
whenever the polygon can be tiled by congruent regular hexagons. The
corresponding stability theory of Gruber \cite{Gruber_AM2004} (see also
\cite{Newman_IEEETIT1982}) implies that optimal configurations are
asymptotically hexagonal, which settles Gersho's conjecture
\cite{Gersho_IEEETIT1979} in two dimensions. In three dimensions the
conjecture is still open. Choksi and Lu \cite{ChoksiLu_CMP2020} proved bounds
on the geometric complexity of optimal CVTs which reduce it to a finite,
albeit very large, computation. On the numerical side, Gonzalez, Choksi and
Nave \cite{ChoksiGonzalezNave_SJSC2021} showed that the low-energy CVTs have
small basins of attraction, which are hard to reach with gradient-based
methods initialized at random. This phenomenon is closely analogous to the
frustration observed in \cite{JaoPromislowSottile_PD2023} for the
Hookean--Voronoi flow. Voronoi-based energies have also been used to model
the self-assembly of rigid shapes \cite{ChoksiLarssonNave_SJAM2016}.

The Hookean--Voronoi energy corresponds to $f(t)=-1/t$. This function is
increasing but singular at the origin, so it falls outside the standing
assumptions of the asymptotic and stability theory in \cite{Gruber_AM2004},
where $f\ge 0$, $f(0)=0$ and $f$ satisfies a growth condition. The two
problems also differ in their scaling. The contribution of a cell to
$\mathcal F$ scales like the square of its area, and the contribution to
$\cI$ like the square root of it. As a result, the mechanism that favors
cells of equal area is a convexity argument for $\mathcal F$ and a concavity
argument for $\cI$. Finally, the natural center of a cell is the barycenter
for $\mathcal F$ and the max-center for $\cI$ (i.e.,
$\operatorname{argmax}_{x} \int_C\frac{\d y}{|y-x|}$). For these reasons we
develop a direct approach to the singular problem, based on a sharp
inequality for polygons, which also provides the quantitative information
needed in the analysis of minimizers.

\subsection{Main results}\label{ss:main-results}

For $k\ge3$ let
\[
\Gamma_k := 2\Big(\frac{k}{\tan(\pi/k)}\Big)^{1/2}\artanh\big(\sin(\pi/k)\big),
\qquad\text{so that}\qquad
\Gamma_6=\sqrt{6\sqrt3}\,\log 3 ,
\]
be the value of $\int_P|y|^{-1}\d y$ for the regular $k$-gon $P$ of unit area
centered at the origin. We denote by $H_1$ the regular hexagon of unit area
centered at the origin.

\medskip

\emph{(i) Regular polygon inequality and exact crystallization.} Our first
result (Proposition~\ref{p:polygon}) is the inequality
\begin{equation}\label{e:polygon}
\int_P \frac{\d y}{|y-x|} \le \Gamma_k\,|P|^{1/2}
\qquad\text{for every convex $k$-gon $P$ and every $x\in P$},
\end{equation}
with equality if and only if $P$ is regular and $x$ is its center, together
with a (qualitative) stability statement: for uniformly non-degenerate
$k$-gons, almost equality in \eqref{e:polygon} forces $P-x$ to be
Hausdorff-close to a rotated regular $k$-gon. In other words, among convex
cells with given area and number of sides, the regular one maximizes the mean
radius. This is an inverse isoperimetric-type inequality in the spirit of
\cite[Remark~2.2]{JaoPromislowSottile_PD2023}. We also show that
$k\mapsto\Gamma_k^2$ is increasing and strictly concave (Lemma~\ref{l:psi}).
Combining these facts with Euler's formula, we extend the lower bound of
\cite{JaoPromislowSottile_PD2023} to arbitrary flat tori and in convex
polygons with at most six sides (Theorem~\ref{t:exact} and
Remark~\ref{r:tori}), and on tori we characterize the equality case: the
energy per site equals the hexagonal value if and only if all Voronoi cells
are congruent regular hexagons centered at their sites.

\medskip

\emph{(ii) Minimal energy in general domains.} Let $\Omega\subset\R^2$ be a
bounded open set satisfying the mild regularity assumptions
$(\Omega_1)$--$(\Omega_2)$ of Section~\ref{s:minimizers} (which hold, for
instance, for convex sets and for Lipschitz domains), and let
$\cE_m(\Omega):=\min\{\cE(X): X\subset\overline\Omega,\ \#X=m\}$, with
$r_*=r_{\Omega,m}$. We prove (Theorem~\ref{t:energy}) that
\begin{equation}\label{e:energy}
\cE_m(\Omega) = |\Omega|\Big(4-\frac{2\Gamma_6}{\sqrt\pi}\Big) + O(m^{-1/2})
\qquad\text{as } m\to\infty,
\end{equation}
or, equivalently,
$\max_{\#X=m}\cI(X)=\Gamma_6\sqrt{|\Omega|\,m}+O(1)$. The leading constant
$4-2\Gamma_6/\sqrt\pi\approx 3.7\cdot10^{-3}$ is the energy per unit area of
the unit-density hexagonal packing. It is small but strictly positive, which
quantifies how far the best packing is from the ideal packing by disks.

\medskip

\emph{(iii) Asymptotic crystallization.} Let $X_m$ be a minimizer of
$\cE_m(\Omega)$. We prove that minimizers are uniformly well distributed: the
minimal distance between sites and the covering radius $\sup_{y\in\Omega}
\dist(y,X_m)$ are both of order $m^{-1/2}$, and all cells have area of order
$m^{-1}$. The number of cells touching $\partial\Omega$ and the number of
interior cells that are not hexagons are $O(\sqrt m)$. Our main structural
result (Theorem~\ref{t:crystallization}) shows that almost all cells are close
to regular hexagons of the correct size: for every $\varepsilon>0$,
\begin{equation}\label{e:crystallization}
\#\Big\{ i :\ \inf_{R\in SO(2)}
\dH\Big(\sqrt{\tfrac{m}{|\Omega|}}\,(V_i-x_i),\,R H_1\Big)>\varepsilon\Big\}
= O_\varepsilon(\sqrt m).
\end{equation}
The order $\sqrt m$ matches the number of cells in a boundary layer of width
comparable to the lattice spacing. It shows that, for global minimizers,
defects can only accumulate at a vanishing fraction of the sites. This is in
sharp contrast with the linear growth of defects observed along the gradient
flow in \cite{JaoPromislowSottile_PD2023}, and indicates that the frustration
reported there is a feature of the energy landscape rather than of the ground
states.

\medskip 

\emph{(iv) General spring laws.} The results (ii) and (iii) only depend on
the behavior of the kernel near the origin. In Section~\ref{s:general} we
show that they hold, with the same orders of the errors, for every
nonincreasing kernel of the form $g(t)=a/t+g_0(t)$, with $a>0$ and $g_0$
Lipschitz, which by the discussion above covers the nonlinear spring laws
with a finite repulsion at full compression (Theorem~\ref{t:general}). The
lower bound in (i), without the characterization of the equality case,
holds for every nonincreasing kernel (Theorem~\ref{t:general-exact}).
For the homogeneous kernels $g(s)=s^{-\alpha}$, $0<\alpha<2$, which for
$1<\alpha<2$ correspond to a divergent repulsion at full compression, we
prove the analogues of the regular polygon inequality and of (ii)--(iii),
with $\max_{\#X=m}\int_\Omega\dist(y,X)^{-\alpha}\d y
=\Gamma_{6,\alpha}|\Omega|^{1-\alpha/2}m^{\alpha/2}+O(m^{(\alpha-1)/2})$,
where $\Gamma_{6,\alpha}$ is the value of the integral for the regular
hexagon of unit area (Theorem~\ref{t:alpha}).

\subsection*{Organization of the paper}
In Section~\ref{s:model} we introduce the model, prove the reformulation
\eqref{e:reformulation} and the existence of minimizers, and discuss
nonlinear spring laws. Section~\ref{s:polygon} contains the regular polygon
inequality \eqref{e:polygon}, its stability and the concavity of
$k\mapsto\Gamma_k^2$, together with the exact crystallization results in
hexagons and on tori. In Section~\ref{s:minimizers} we establish the basic
properties of minimizers in general domains (separation, covering, area
bounds, control of boundary and non-hexagonal cells) and prove
\eqref{e:energy}. Section~\ref{s:crystal} is devoted to the proof of
\eqref{e:crystallization}. In Section~\ref{s:general} we discuss the
extension to general kernels with the same singularity as the Hookean one,
and in Section~\ref{s:alpha} the kernels $s^{-\alpha}$, $0<\alpha<2$.

\section{The model}\label{s:model}

In this section we fix the notation, give a precise definition of the energy
for arbitrary partitions, and show that the problem reduces to the
maximization of the functional $\cI$ over configurations of points. We
also discuss the analogous reduction for nonlinear spring laws and prove the
existence of optimal configurations.

\subsection{Notation}
For $x\in\R^2$ and $r>0$ we denote by $B(x,r)$ the open disk of center $x$ and
radius $r$, by $|E|$ the Lebesgue measure of a measurable set $E\subset\R^2$
and by $\dH$ the Hausdorff distance between compact sets. For a finite set
$X\subset\R^2$ we write $\dist(y,X):=\min\{|y-x| : x \in X\}$.
Throughout the paper
$\Omega\subset\R^2$ is a bounded open set; further assumptions (convexity,
Lipschitz regularity) will be stated when needed.

A \emph{configuration} is a
finite set $X=\{x_1,\dots,x_m\}\subset\overline\Omega$ of distinct points,
and its Voronoi partition is $\mathcal V(X)=\{V_1,\dots,V_m\}$, where
\[
V_i:=\big\{y\in\Omega:\ |y-x_i|\le|y-x_j|\ \text{for all } j\neq i\big\}.
\]
The cells cover $\Omega$ and two distinct cells intersect only on a subset of
a line, so that $\mathcal V(X)$ is a partition of $\Omega$ up to null sets.
If $\Omega$ is convex, every $V_i$ is convex (as the intersection of $\Omega$
with finitely many half-planes) and contains $x_i$ in its closure. We denote
by $H_a$ the regular hexagon of area $a>0$ centered at the origin with two
sides parallel to the $x_1$-axis, and we set
\[
\Gamma_k:=2\Big(\frac{k}{\tan(\pi/k)}\Big)^{1/2}\artanh\big(\sin(\pi/k)\big),
\qquad k\ge3,
\qquad
\Gamma_6=\sqrt{6\sqrt3}\,\log3\approx3.5416 .
\]
As shown in Section~\ref{s:polygon}, $\Gamma_k=\int_P|y|^{-1}\d y$ for the
regular $k$-gon $P$ of unit area centered at the origin. For comparison, if
$D_1$ is the disk of unit area centered at the origin, then
$\int_{D_1}|y|^{-1}\d y=2\sqrt\pi\approx3.5449$; the regular hexagon is thus
remarkably close to the disk, which is the absolute maximizer (see
Proposition~\ref{p:disk}).

\subsection{Energy of a cell and of a partition}
Let $C\subset\R^2$ be a closed convex set and let $x\in C$. For
$\theta\in[0,2\pi)$ let $r(\theta)$ be the length of the segment
$\{x+se^{i\theta}: s\ge0\}\cap C$, so that
\[
C=\Big\{x+se^{i\theta}:\ 0\le s\le r(\theta), \; \theta\in [0, 2\pi)\Big\}.
\]
Integrating in polar coordinates
centered at $x$,
\begin{equation}\label{e:polar}
|C|=\frac12\int_0^{2\pi}r(\theta)^2\,\d\theta,
\qquad
\int_C\frac{\d y}{|y-x|}=\int_0^{2\pi}r(\theta)\,\d\theta .
\end{equation}
Hence, expanding the square, the Hookean energy of the cell $C$ with center
$x$ and rest length $r_*>0$ is
\[
\int_0^{2\pi}\big(r(\theta)-r_*\big)^2\d\theta
=2|C|+2\pi r_*^2-2r_*\int_C\frac{\d y}{|y-x|}.
\]
The left-hand side requires $C$ to be star-shaped with respect to $x$, while
the right-hand side makes sense for every measurable set $C$ and every
$x\in\R^2$. We take it as the definition of the energy in general.

\begin{definition}
Let $r_*>0$. For a measurable set $C\subset\R^2$ and $x\in\R^2$ we set
\[
\cE(C,x):=2|C|+2\pi r_*^2-2r_*\int_C\frac{\d y}{|y-x|}.
\]
If $\mathcal T=\{C_1,\dots,C_m\}$ is a partition of $\Omega$ into measurable
sets (that is, $|C_i\cap C_j|=0$ for $i\neq j$ and $\Omega=\bigcup_iC_i$ up to
a null set) and $X=\{x_1,\dots,x_m\}$ with $x_i\in\overline{C_i}$, we set
\[
\cE_{\mathcal T}(X):=\sum_{i=1}^m\cE(C_i,x_i)
=2|\Omega|+2\pi m\,r_*^2-2r_*\sum_{i=1}^m\int_{C_i}\frac{\d y}{|y-x_i|}.
\]
\end{definition}

For the Voronoi partition, \eqref{e:polar} shows that $\cE_{\mathcal
V(X)}(X)$ coincides with the Hookean--Voronoi energy \eqref{e:JPS} of
\cite{JaoPromislowSottile_PD2023} whenever the cells are star-shaped with
respect to their sites (for instance, when $\Omega$ is convex). The next
lemma shows that, among all partitions, the Voronoi one is selected by the
energy itself: once the centers are fixed, assigning every point of $\Omega$
to the closest center is the most favorable choice.

\begin{lemma}[Optimality of the Voronoi partition]\label{l:voronoi}
For every partition $\mathcal T$ of $\Omega$ and every admissible $X$,
\[
\cE_{\mathcal T}(X)\ \ge\ \cE_{\mathcal V(X)}(X)
=2|\Omega|+2\pi m\,r_*^2-2r_*\,\cI(X),
\qquad
\cI(X):=\int_\Omega\frac{\d y}{\dist(y,X)} .
\]
\end{lemma}

\begin{proof}
Since $|C|$ enters $\cE_{\mathcal T}$ only through the constant
$2|\Omega|$, we only need to compare the singular integrals. For every $i$
and every $y$ we have
\[
\frac{1}{|y-x_i|}\le\max_j\frac{1}{|y-x_j|}=\frac{1}{\dist(y,X)},
\]
with equality if $y\in V_i$. Integrating over $C_i$, summing over $i$ and
using that both $\mathcal T$ and $\mathcal V(X)$ are partitions of $\Omega$
up to null sets, we obtain
\[
\sum_{i=1}^m\int_{C_i}\frac{\d y}{|y-x_i|}
\le\sum_{i=1}^m\int_{C_i}\frac{\d y}{\dist(y,X)}
=\int_\Omega\frac{\d y}{\dist(y,X)}
=\sum_{i=1}^m\int_{V_i}\frac{\d y}{|y-x_i|}.
\]
Multiplying by $-2r_*<0$ and adding the constant $2|\Omega|+2\pi m r_*^2$
gives the conclusion.
\end{proof}

From now on we only consider Voronoi partitions and write
$\cE(X):=\cE_{\mathcal V(X)}(X)$. Since $|\Omega|$ and $m$ are fixed,
minimizing $\cE$ among configurations of $m$ points is equivalent to
maximizing $\cI$, independently of $r_*$. We fix the rest length
\[
r_*=r_{\Omega,m}:=\Big(\frac{|\Omega|}{\pi m}\Big)^{1/2},
\qquad\text{so that}\qquad
\cE(X)=4|\Omega|-2\Big(\frac{|\Omega|}{\pi m}\Big)^{1/2}\cI(X),
\]
and we define
\[
\cE_m(\Omega):=\inf\big\{\cE(X):\ X\subset\overline\Omega,\ \#X=m\big\},
\qquad
\cI_m(\Omega):=\sup\big\{\cI(X):\ X\subset\overline\Omega,\ \#X=m\big\}.
\]
With this choice of $r_*$, a configuration with $\cE(X)=0$ would consist of
cells that are disks of radius $r_*$ centered at their sites, which is of
course impossible: $\cE_m(\Omega)$ measures the unavoidable frustration of
the packing.

\subsection{Nonlinear spring laws}\label{ss:springs}
The reduction above is not specific to Hookean springs. Let the arms have an
energy density $\Phi\in C^1([0,\infty))$, so that a cell $C$, star-shaped
with respect to $x\in C$, has energy
\[
\int_0^{2\pi}\Phi(r(\theta))\,\d\theta.
\]
Since $\Phi(r)=\Phi(0)+\int_0^r\frac{\Phi'(s)}{s}\,s\,\d s$, integration in
polar coordinates gives
\[
\int_0^{2\pi}\Phi\big(r(\theta)\big)\,\d\theta
	=2\pi\Phi(0)+\int_C \frac{\Phi'(|y-x|)}{|y-x|}\,\d y.
\]
As for the Hookean energy, the right-hand side defines the energy of an
arbitrary measurable cell. It is convenient to set $g(s):=2c-\frac{\Phi'(s)}{s}$,
where $c$ is any constant. The term $2c$ contributes $2c|C|$, which sums to
the constant $2c|\Omega|$ over a partition. Equivalently,
$\Phi(r)=\Phi(0)+c\,r^2-\int_0^rg(s)\,s\,\d s$. Hence, for
every partition $\mathcal T=\{C_1, \ldots, C_m\}$ which is star-shaped with
respect to the centers $X=\{x_1, \ldots, x_m\}$, we have that
\[
\sum_{i=1}^m\int_0^{2\pi}\Phi\big(r_i(\theta)\big)\,\d\theta
	=2\pi m\,\Phi(0)+2c|\Omega|-\sum_{i=1}^m\int_{C_i}g(|y-x_i|)\,\d y ,
\]
and the problem is equivalent to maximizing $\sum_i\int_{C_i}g(|y-x_i|)\,\d y$.
We make the following observations.
	\begin{itemize}
		\item[(a)] If $g$ is nonincreasing, the proof of Lemma~\ref{l:voronoi}
		applies verbatim: the optimal partition is the Voronoi one, and the problem
		reduces to maximizing
		\begin{equation}
		\cI_g(X):=\int_\Omega g(\dist(y,X))\,\d y.
		\end{equation}

		\noindent The monotonicity of $g$
	 	is the condition $\Phi'(s)/s$ nondecreasing. If it fails, assigning each
		point to the nearest site is in general no longer optimal. The Hookean law
		$\Phi(r)=(r-r_*)^2$ gives $\Phi'(s)/s=2-2r_*/s$, that is $c=1$ and
		$g(s)=2r_*/s$.

		\item[(b)] A sufficient condition, for $\Phi\in C^2$, is that $\Phi'$ be
		convex and $\Phi'(0)\le0$. Indeed, convexity of $\Phi'$ gives
		$\Phi'(0)\ge\Phi'(s)-s\Phi''(s)$, hence
		$$\left(\frac{\Phi'(s)}{s}\right)'=\frac{s\Phi''(s)-\Phi'(s)}{s^2}
		\geq-\frac{\Phi'(0)}{s^2}\geq0.$$
		Thus
		stiffening springs are admissible, while softening springs may violate the
		condition at large elongations.
		\item[(c)] As $s\to0$, $g(s)=2c-\Phi'(s)/s\sim-\Phi'(0)/s$ whenever
		$\Phi'(0)<0$, that is, when the arms exert a finite outward force at full
		compression. More precisely, if $\Phi\in C^3([0,\infty))$, then
		\begin{equation}\label{e:g-decomposition}
		g(s)=\frac{a}{s}+g_0(s),
		\qquad a:=-\Phi'(0),
		\qquad g_0(s):=2c-\int_0^1\Phi''(ts)\,\d t ,
		\end{equation}
		and $g_0$ is Lipschitz on bounded intervals. The singularity $1/s$ of the
		Hookean model is therefore generic in this class. Kernels that are more
		singular, such as $s^{-\alpha}$ with
		$1<\alpha<2$, correspond to densities that are not $C^1$ at the origin, with
		a divergent repulsion $\Phi'(r)\to-\infty$ as $r\to0$. The identity above
		still holds in this case provided $\Phi(0)$ is finite, which is equivalent to
		$\int_0^1g(s)\,s\,\d s<\infty$, that is, to the local integrability of $g(|y|)$
		in the plane.
	\end{itemize}
The extent to which the results of this paper hold for general kernels $g$
is discussed in Section~\ref{s:general}.

\subsection{Existence of maximizers}
We now show that optimal configurations exist for every $m$, also for the
general kernels of Section~\ref{ss:springs}. The only point requiring some
care is that, when $g$ is singular, the functional $\cI_g$ is not obviously
continuous with respect to the positions of the points, and that a
maximizing sequence might, in principle, make two points collide.

\begin{lemma}\label{l:existence}
Let $g:(0,+\infty)\to \R$ be continuous and nonincreasing, strictly
decreasing on some interval $(0,s_0)$, and such that
$\limsup_{s\to 0^+} s^\alpha g(s) < +\infty$ for some $\alpha <2$.
Then, for every $m\geq1$ the supremum
$$\cI_{m,g}(\Omega):= \sup\left\{\int_\Omega g(\dist(y,X)) \, \d y:\ X\subset\overline\Omega,\ \#X=m\right\}$$
is finite and is attained by a configuration of $m$ distinct points of
$\overline\Omega$. In particular, $\cI_m(\Omega)$ is attained and
$\cE_m(\Omega)$ is a minimum.
\end{lemma}

\begin{proof}
It is convenient to drop the requirement that the points are distinct and
to consider the function $F:\overline{\Omega}^m\to\R$,
$$F(x_1,\dots,x_m):=\int_\Omega
g(\dist(y, X))\,\d y,\qquad X=\{x_1,\dots,x_m\},$$
where $X$ may now have fewer than $m$ elements. The proof consists of three
steps: $F$ is finite, $F$ is continuous, and its maximum is attained at a
configuration of distinct points.

\emph{Step 1: $F$ is finite.} Increasing $\alpha$ if necessary, we may assume
$0<\alpha<2$. By assumption there are $C>0$ and $s_*\in(0,s_0)$ such that
$g(s) \leq C s^{-\alpha}$ for $0<s\leq s_*$. Since $y\in\Omega$ and
$X\subset\overline\Omega$, we have $\dist(y,X)\le\diam(\Omega)$, so that
$g(\dist(y,X))\ge g(\diam(\Omega))$ and $F>-\infty$. On the other hand, if
$\dist(y,X)\ge s_*$ then $g(\dist(y,X))\le g(s_*)$, while if
$\dist(y,X)<s_*$ then
$g(\dist(y,X))\le C\dist(y,X)^{-\alpha}\le C\sum_i|y-x_i|^{-\alpha}\mathbf 1_{B(x_i,s_*)}(y)$.
Therefore
\begin{align*}
F(x_1, \ldots, x_m) &\leq |\Omega|\, |g(s_*)| + C\sum_{i=1}^m \int_{B(x_i, s_*)}|y-x_i|^{-\alpha}\, \d y
= |\Omega|\, |g(s_*)| + 2\pi m C\frac{s_*^{2-\alpha}}{2-\alpha} <+\infty .
\end{align*}

\emph{Step 2: $F$ is continuous.} We approximate $g$ by bounded kernels. For
$M>0$ let $\varphi_M(t):=\min\{g(t),M\}$ for $t>0$; since $g$ is
nonincreasing, $\varphi_M$ extends continuously to $t=0$ by
$\varphi_M(0) := \min\{\lim_{t\to 0^+} g(t), M\}$. Let $F_M$ be defined as $F$
with $g$ replaced by $\varphi_M$. Since
$|\dist(y,X)-\dist(y,X')|\leq\max_i|x_i-x'_i|$ and $\varphi_M$ is uniformly
continuous on $[0, \diam(\Omega)]$, each $F_M$ is continuous on
$\overline\Omega^m$. We claim that $F_M\to F$ uniformly. Let $M>\max\{g(s_*),0\}$
and $\rho_M:=(C/M)^{1/\alpha}$. If $g(\dist(y,X))>M$, then
$\dist(y,X)<s_*$ and hence $C\dist(y,X)^{-\alpha}>M$, that is,
$\dist(y,X)<\rho_M$. Therefore, arguing as in Step~1,
\begin{align*}
0&\leq F(x_1, \ldots, x_m)-F_M(x_1, \ldots, x_m)\leq
\int_{\{g(\dist(\cdot, X))>M\}}
g\big(\dist(y, X)\big) \, \d y\\
&\leq C\sum_{i=1}^m\int_{B(x_i,\rho_M)}
\frac{\d y}{|y-x_i|^{\alpha}}=\frac{2\pi mC}{2-\alpha}\,\rho_M^{2-\alpha}
=\frac{2\pi mC}{2-\alpha}\Big(\frac{C}{M}\Big)^{\frac{2-\alpha}{\alpha}},
\end{align*}
which tends to zero as $M\to\infty$ uniformly in $(x_1,\dots,x_m)$. Hence
$F$ is continuous, as a uniform limit of continuous functions.

\emph{Step 3: the maximum is attained at distinct points.} By compactness of
$\overline\Omega^m$, $F$ attains its maximum at some $(x_1, \ldots, x_m)$,
and clearly $\max F\ge\cI_{m,g}(\Omega)$. Assume by contradiction that the
set $X=\{x_1,\dots,x_m\}$ has $k<m$ elements. Choose $z\in\Omega\setminus X$,
let $r:=\dist(z,X)>0$ and let $\rho<\min\{r/4,s_0/3\}$ be such that
$B(z,\rho)\subset\Omega$. Then $X':=X\cup\{z\}$ satisfies
$\dist(y,X')\le \dist(y,X)$ for every $y$, so that the integrand can only
increase. Moreover, for $y\in B(z,\rho)$ we have $\dist(y,X')<\rho$ and
$\dist(y,X)\geq r-\rho\ge3\rho$, so that, since $g$ is strictly decreasing
on $(0,s_0)$ and nonincreasing everywhere,
$g(\dist(y,X'))\ge g(\rho)>g(3\rho)\ge g(\dist(y,X))$. Hence
$$\int_\Omega g(\dist(y,X'))\,\d y>\int_\Omega g(\dist(y,X))\,\d y=F(x_1, \ldots, x_m).$$
Completing $X'$ with $m-k-1$ further distinct points (which, again, can only
increase the integral) we obtain a point of $\overline\Omega^m$ where $F$ is
strictly larger than its maximum, a contradiction. Thus $X$ consists of $m$
distinct points and $F(x_1,\dots,x_m)=\cI_{m,g}(\Omega)$. The last statement
follows by taking $g(s)=1/s$, for which $\alpha=1$.
\end{proof}

\section{The regular polygon inequality}\label{s:polygon}

In this section we prove the sharp inequality \eqref{e:polygon}, which is the
basic tool of the paper and is reminiscent of the arguments in \cite{JaoPromislowSottile_PD2023}. The idea is to split a convex polygon into the
triangles having a vertex at the center $x$ and a side of the polygon as
opposite side. For each triangle, the integral of $|y-x|^{-1}$ and the area
can be written as one-dimensional integrals of $\sec\theta$ and
$\sec^2\theta$, respectively, and the inequality reduces to elementary
properties of these integrals (Lemmas~\ref{l:sec}--\ref{l:psi}). We start
with the analogous, but much simpler, inequality for arbitrary sets, which
will also be used in the sequel to estimate the contribution of cells that
are not polygons with a controlled number of sides.

\subsection{A rearrangement bound}

\begin{proposition}\label{p:disk}
For every measurable set $E\subset\R^2$ with finite measure and every
$x\in\R^2$,
\[
\int_E\frac{\d y}{|y-x|}\le2\sqrt{\pi|E|},
\]
that is, the left-hand side is maximized by the disk centered at $x$ with
the same area as $E$.
\end{proposition}

\begin{proof}
The idea is that $|y-x|^{-1}$ is a decreasing function of $|y-x|$, so that,
for a given area, the integral is largest when $E$ is concentrated around
$x$. By the layer-cake formula, and since $\{y:\ |y-x|^{-1}>t\}=B(x,1/t)$,
\[
\int_E\frac{\d y}{|y-x|}=\int_0^\infty\big|E\cap B(x,1/t)\big|\,\d t
\le\int_0^\infty\min\Big\{|E|,\frac{\pi}{t^2}\Big\}\,\d t .
\]
Setting $t_0:=(\pi/|E|)^{1/2}$, the last integral equals
$t_0|E|+\pi/t_0=2\sqrt{\pi|E|}$.
\end{proof}

\subsection{Three lemmas on the secant function}
For $\theta\in (-\pi/2,\pi/2)$ let
\begin{gather*}
L(\theta):=\log(\sec\theta+\tan\theta)=\artanh(\sin\theta)
=\int_0^\theta\sec\alpha\,\d\alpha,\\
f(\theta):=\frac{\big(\int_{-\theta}^{\theta}\sec\alpha\,\d\alpha\big)^2}
{\int_{-\theta}^{\theta}\sec^2\alpha\,\d\alpha}
=\frac{2L(\theta)^2}{\tan\theta}\quad(\theta\neq0),\qquad f(0)=0.
\end{gather*}
As we will see in the proof of Proposition~\ref{p:polygon}, if $T$ is an
isosceles triangle with apex $x$ and apex angle $2\theta$, then
$(\int_T|y-x|^{-1}\d y)^2=2f(\theta)|T|$; thus $f$ measures the efficiency of
a triangular sector. Since $L(\theta)\sim\log\frac{2}{\pi/2-\theta}$ and
$\tan\theta\sim(\pi/2-\theta)^{-1}$ as $\theta\to\pi/2$, we also set
$f(\pi/2):=0$, so that $f$ is continuous on $[0,\pi/2]$.

The first lemma says that, among all angular sectors of given amplitude, the
symmetric one (i.e., the isosceles triangle) is the most efficient.

\begin{lemma}\label{l:sec}
Let $-\pi/2<\theta^-<\theta^+<\pi/2$ and $\beta:=\theta^+-\theta^-$. Then
\[
\Big(\int_{\theta^-}^{\theta^+}\sec\alpha\,\d\alpha\Big)^2
\le f\Big(\frac\beta2\Big)\int_{\theta^-}^{\theta^+}\sec^2\alpha\,\d\alpha,
\]
with equality if and only if $\theta^-=-\theta^+$.
In other words, among intervals of given length, the ratio between
$(\int\sec)^2$ and $\int\sec^2$ is maximized by the symmetric one.
\end{lemma}

\begin{proof}
Write the interval as $[t-\beta/2,t+\beta/2]$ with $|t|<\pi/2-\beta/2$ and set
\[
A(t):=\int_{t-\beta/2}^{t+\beta/2}\sec\tau\,\d\tau,
\qquad
B(t):=\int_{t-\beta/2}^{t+\beta/2}\sec^2\tau\,\d\tau,
\qquad
\mathcal R(t):=\frac{A(t)^2}{B(t)} .
\]
Since $\mathcal R(0)=f(\beta/2)$, we have to show that $\mathcal R$ attains
its maximum only at $t=0$. As $\sec$ is even, $\mathcal R$ is even, and it
suffices to show that $\mathcal R'<0$ for $t>0$. With $a:=t+\beta/2$ and
$b:=t-\beta/2$ we have $A'=\sec a-\sec b$ and
$B'=\sec^2a-\sec^2b=(\sec a-\sec b)(\sec a+\sec b)$, hence
\[
\frac{\mathcal R'}{\mathcal R}=\frac{2A'}{A}-\frac{B'}{B}
=\frac{\sec a-\sec b}{A\,B}\Big(2B-A\,(\sec a+\sec b)\Big).
\]
For $t>0$ we have $|a|>|b|$, hence $\sec a>\sec b$, and it remains to prove
that $2B< A(\sec a+\sec b)$. Set $u:=\tan a>v:=\tan b$ and
$\gamma(s):=\sqrt{1+s^2}$. The change of variables $s=\tan\tau$, for which
$\d s=\sec^2\tau\,\d\tau$ and $\sec\tau=\gamma(s)$, gives
$A=\int_v^u \gamma(s)^{-1}\d s$ and $B=u-v$, while $\sec a=\gamma(u)$ and
$\sec b=\gamma(v)$. By the Cauchy--Schwarz inequality (which is strict, since
$\gamma$ is not constant on $[v,u]$) and the Hermite--Hadamard inequality
$\frac{1}{u-v}\int_v^u\gamma\le\frac{\gamma(u)+\gamma(v)}{2}$ for the convex
function $\gamma$,
\[
(u-v)^2<\int_v^u\gamma(s)\,\d s\int_v^u\frac{\d s}{\gamma(s)}
\le(u-v)\,\frac{\gamma(u)+\gamma(v)}{2}\int_v^u\frac{\d s}{\gamma(s)}.
\]
Dividing by $(u-v)/2$, this is exactly $2B<A(\sec a+\sec b)$.
\end{proof}

The second lemma is the key concavity property, which will be responsible
for the equidistribution of the angles in the polygon inequality and, through
Lemma~\ref{l:psi}, for the preference of hexagons.

\begin{lemma}\label{l:fconcave}
The function $f$ is strictly concave on $[0,\pi/2]$ and strictly increasing
on $[0,\pi/3]$.
\end{lemma}

\begin{proof}
A direct computation, using $L'=\sec$, gives
\begin{gather*}
f'(\theta)=\frac{2L(\theta)}{\sin^2\theta}\big(2\sin\theta-L(\theta)\big),
\\
f''(\theta)=\frac{4\big(L(\theta)-\sin\theta\big)\big(\cos^2\theta\,
L(\theta)-\sin\theta\big)}{\sin^3\theta\cos\theta},
\qquad\theta\in(0,\pi/2).
\end{gather*}
Since $L(\theta)=\artanh(\sin\theta)=\int_0^{\sin\theta}(1-t^2)^{-1}\d t$ and
$1<(1-t^2)^{-1}<(1-\sin^2\theta)^{-1}$ for $0<t<\sin\theta$, we have
$\sin\theta<L(\theta)<\sin\theta/\cos^2\theta$. Hence the numerator of
$f''$ is negative and the denominator positive, so that $f''<0$ on
$(0,\pi/2)$; by continuity, $f$ is strictly concave on $[0,\pi/2]$. As for
the monotonicity, the function $s\mapsto\artanh(s)/s=\sum_{n\ge0}s^{2n}/(2n+1)$
is increasing on $(0,1)$, and at $s=\sin(\pi/3)=\sqrt3/2$ it takes the value
$\frac{2}{\sqrt3}\log(2+\sqrt3)\approx1.52<2$. Thus $L(\theta)<2\sin\theta$
and $f'(\theta)>0$ for $\theta\in(0,\pi/3]$.
\end{proof}

\begin{lemma}\label{l:psi}
The function $\psi(k):=2kf(\pi/k)$, defined for real $k\ge3$, is strictly increasing 
and strictly concave.
\end{lemma}

\begin{proof}
Since $f$ is concave with $f(0)=0$, for $t\in(0,\pi/2)$ the tangent line at $t$ lies 
above the graph, and evaluating it at $0$ gives $f(t)-tf'(t)> f(0)=0$, with strict inequality 
by strict concavity. Differentiating, and using $\pi/k\in(0,\pi/3]$,
\[
\psi'(k)=2\Big[ f\Big(\frac\pi k\Big)-\frac\pi kf'\Big(\frac\pi k\Big) \Big] >0,
\qquad
\psi''(k)=\frac{2\pi^2}{k^3}f''\Big(\frac\pi k\Big)<0.\qedhere
\]
\end{proof}

A direct computation shows that $\psi(k)=\Gamma_k^2$:
indeed $2kf(\pi/k)=4k\,L(\pi/k)^2/\tan(\pi/k)$. Lemma~\ref{l:psi} thus
contains the monotonicity and concavity of $k\mapsto\Gamma_k^2$ 
stated in the introduction.

\subsection{The inequality and its stability}
We can now prove the main result of this section. In what follows, a convex
$k$-gon is a compact convex polygon with exactly $k$ sides, and $M_k$
denotes the regular $k$-gon of unit area centered at the origin with a vertex
on the positive $x_1$-axis (so that $M_6$ is a rotation of $H_1$).

\begin{proposition}[Regular polygon inequality]\label{p:polygon}
\
\begin{itemize}
\item[(i)] Let $P\subset\R^2$ be a convex $k$-gon, $k\ge3$, and let $x\in P$.
Then
\[
\int_P\frac{\d y}{|y-x|} \leq \Gamma_k |P|^{1/2},
\]
with equality if and only if $P$ is a regular $k$-gon and $x$ is its center.
In particular, $\int_{M_k}|y|^{-1}\d y=\Gamma_k$.
\item[(ii)] (Stability) Let $0<r<R$ and let $(P_n)$ be a sequence of convex
$k$-gons with $|P_n|=1$ and $B(0,r)\subset P_n\subset B(0,R)$. If
$\int_{P_n}|y|^{-1}\d y\to\Gamma_k$, then
$\inf_{Q\in SO(2)}\dH(P_n,QM_k)\to0$.
\end{itemize}
\end{proposition}

\begin{proof}
(i) \emph{Decomposition into triangles.} Let $\ell_1,\dots,\ell_k$ be the
sides of $P$ and let $T_i$ be the triangle with vertex $x$ and opposite side
$\ell_i$. Since $P$ is convex and $x\in P$, the triangles $T_i$ cover $P$
and have pairwise disjoint interiors. Let $h_i\ge0$ be the distance of $x$
from the line containing $\ell_i$, and let $\beta_i\in[0,\pi]$ be the angle
under which $\ell_i$ is seen from $x$. If $x$ is an interior point of $P$,
then $h_i>0$ for every $i$ and $\sum_i\beta_i=2\pi$. If $x$ lies in the
relative interior of a side $\ell_j$, then $h_j=0$, $\beta_j=\pi$, $T_j$ is
degenerate, and again $\sum_i\beta_i=2\pi$. If $x$ is a vertex of $P$, then
the two sides containing $x$ have $h_i=\beta_i=0$, while the other ones are
seen under a total angle equal to the interior angle of $P$ at $x$, so that
$\sum_i\beta_i<\pi$. In all cases,
\begin{equation}\label{e:angles}
\sum_{i=1}^k\beta_i\le2\pi .
\end{equation}

\emph{Estimate on each triangle.} If $h_i>0$, we use polar coordinates
centered at $x$, with $\theta=0$ in the direction orthogonal to $\ell_i$
and pointing towards it. Since the ray in direction $\theta$ hits the line
containing $\ell_i$ at distance $h_i\sec\theta$, the triangle $T_i$ is
parameterized as
\[
T_i = \Big\{x+r e^{i\theta} : \theta_i^-\le\theta\le\theta_i^+, \; 0\leq r\leq h_i\sec\theta\Big\}
\]
for some $-\pi/2<\theta_i^-<\theta_i^+<\pi/2$ with
$\theta_i^+-\theta_i^-=\beta_i$. Therefore
\[
\int_{T_i}\frac{\d y}{|y-x|}
=h_i\int_{\theta_i^-}^{\theta_i^+}\sec\theta\,\d\theta,
\qquad
|T_i|=\frac{h_i^2}{2}\int_{\theta_i^-}^{\theta_i^+}\sec^2\theta\,\d\theta ,
\]
and Lemma~\ref{l:sec} gives
\begin{equation}\label{e:triangle}
\int_{T_i}\frac{\d y}{|y-x|} 
\leq \left[ 2f \left(\frac{\beta_i}{2}\right) |T_i| \right]^{1/2}.
\end{equation}
If $h_i=0$, then $T_i$ is degenerate, the left-hand side vanishes, and
\eqref{e:triangle} holds trivially.

\emph{Summation.} We sum \eqref{e:triangle} over $i$ and apply the
Cauchy--Schwarz inequality, then Jensen's inequality for the concave function
$f$ on $[0,\pi/2]$ (Lemma~\ref{l:fconcave}) and finally the monotonicity of
$f$ on $[0,\pi/3]$, which applies because $\frac1k\sum_i\frac{\beta_i}{2}\le
\frac\pi k\le\frac\pi3$ by \eqref{e:angles}:
\begin{equation}\label{e:polygon-chain}
\begin{split}
\int_P\frac{\d y}{|y-x|}&\le\Big(\sum_{i=1}^k|T_i|\Big)^{1/2}
  \left[ 2\sum_{i=1}^kf\Big(\frac{\beta_i}{2}\Big)\right]^{1/2} \\
&\leq |P|^{1/2}\left[ 2kf\Big(\frac1k\sum_{i=1}^k\frac{\beta_i}{2}
  \Big)\right]^{1/2} \leq |P|^{1/2}\Big[2kf\Big(\frac\pi k\Big)\Big]^{1/2}.
\end{split}
\end{equation}
Since $2kf(\pi/k)=\psi(k)=\Gamma_k^2$, this is the claimed inequality.

\emph{Equality case.} Assume that equality holds. Then equality holds in
each step of \eqref{e:polygon-chain}. By the strict monotonicity of $f$ on
$[0,\pi/3]$, $\sum_i\beta_i=2\pi$, which excludes that $x$ is a vertex. By
the strict concavity of $f$, all $\beta_i$ are equal to $2\pi/k<\pi$, which
excludes that $x$ lies on a side; hence $x$ is an interior point and all
$h_i$ are positive. Equality in \eqref{e:triangle} and the equality case in
Lemma~\ref{l:sec} show that each sector is symmetric with respect to the
direction orthogonal to $\ell_i$, i.e., the foot of the perpendicular from
$x$ is the midpoint of $\ell_i$. The equality case in the Cauchy--Schwarz
inequality, together with the equality of the $\beta_i$, gives
$|T_1|=\dots=|T_k|$; since $|T_i|=h_i^2\tan(\pi/k)$, all the $h_i$ are
equal. Thus all sides are at the same distance from $x$, are seen from $x$
under the same angle and are bisected by the foot of the perpendicular from
$x$: $P$ is a regular $k$-gon centered at $x$. Conversely, if $P$ is regular
and centered at $x$, all the inequalities in \eqref{e:polygon-chain} are
equalities. In particular, for $P=M_k$ and $x=0$ we obtain
$\int_{M_k}|y|^{-1}\d y=\Gamma_k$.

(ii) The proof is by compactness: limits of almost optimal polygons are
optimal, and therefore regular by (i). Assume by contradiction that there
are $\varepsilon_0>0$ and a subsequence, not relabeled, with
$\inf_{Q\in SO(2)}\dH(P_n,QM_k)\ge\varepsilon_0$.

\emph{Convergence of the polygons.} By the Blaschke selection theorem, up to
a further subsequence $P_n\to P$ in the Hausdorff distance, where $P$ is
compact and convex, and $\overline{B(0,r)}\subset P\subset
\overline{B(0,R)}$. Moreover $\mathbf 1_{P_n}\to\mathbf 1_P$ almost
everywhere. Indeed, if $y\in\operatorname{int}P$, then $B(y,\rho)\subset P$
for some $\rho>0$, and for $n$ large each of the four points
$y\pm\frac\rho2e_1$, $y\pm\frac\rho2e_2$ is at distance less than
$\rho/4$ from a point of $P_n$; the convex hull of these four points of
$P_n$ contains $y$, so that $y\in P_n$ by convexity. If $y\notin P$, then
$\dist(y,P)>0$ and $y\notin P_n$ for $n$ large. Since $\partial P$ is
negligible, by dominated convergence (with dominating function
$|y|^{-1}\mathbf 1_{B(0,R)}$) we obtain $|P|=1$ and
$$\int_P\frac{\d y}{|y|}=\lim_{n\to\infty}\int_{P_n}\frac{\d y}{|y|}=\Gamma_k.$$

\emph{The limit is a polygon with at most $k$ sides.} Each $P_n$ can be
written as $\bigcap_{j=1}^k\{y:\ y\cdot\nu_j^n\le h_j^n\}$ with $\nu_j^n\in
S^1$ and, since $B(0,r)\subset P_n\subset B(0,R)$, $r\le h_j^n\le R$. Up to
subsequences $\nu_j^n\to\nu_j$ and $h_j^n\to h_j\in[r,R]$, and the a.e.\
convergence of the indicator functions shows that
$P=\bigcap_j\{y\cdot\nu_j\le h_j\}$ up to a null set, hence everywhere,
both sets being closed and convex with nonempty interior. Therefore $P$ is a
convex polygon with $k'\le k$ sides (some constraints may become redundant
in the limit), and $k'\ge3$ because $P$ has nonempty interior.

\emph{Conclusion.} By (i) applied with $x=0$, and by the monotonicity of
$k\mapsto\Gamma_k$ (Lemma~\ref{l:psi}),
$\Gamma_k=\int_P|y|^{-1}\d y\le\Gamma_{k'}\le\Gamma_k$. Since $\Gamma_k$ is
strictly increasing in $k$, we get $k'=k$, and the equality case in (i)
shows that $P$ is a regular $k$-gon of unit area centered at the origin,
that is, $P=QM_k$ for some $Q\in SO(2)$. This contradicts
$\dH(P_n,QM_k)\ge\varepsilon_0$ for all $n$.
\end{proof}

\subsection{Exact crystallization}
We now combine Proposition~\ref{p:polygon} and Lemma~\ref{l:psi} with Euler's
formula. The strategy is the following: Proposition~\ref{p:polygon} bounds
the contribution of each Voronoi cell in terms of its number of sides $k_i$
and its area; the Cauchy--Schwarz inequality and the concavity of
$\psi(k)=\Gamma_k^2$ reduce the estimate to the average number of sides;
and Euler's formula shows that this average is at most $6$.

\begin{theorem}\label{t:exact}
Let $\Omega$ be a convex polygon with $k_0\le6$ sides. Then for every
configuration $X$ of $m$ points in $\overline\Omega$,
\[
\cI(X)\le\Gamma_6\sqrt{|\Omega|\,m},
\qquad\text{equivalently}\qquad
\cE(X)\ge|\Omega|\Big(4-\frac{2\Gamma_6}{\sqrt\pi}\Big).
\]
Equality holds if and only if $m=1$, $\Omega$ is a regular hexagon and $x_1$
is its center. In particular, the inequality is strict for $m\ge2$.
\end{theorem}

\begin{proof}
\emph{Euler's formula.} The Voronoi cells $V_i$ are convex polygons; let
$k_i\ge3$ be the number of sides of $V_i$. Consider the planar graph $G$
whose vertices are the vertices of the cells and whose edges are the
segments into which the boundaries of the cells are divided by these
vertices. An edge contained in $\partial\Omega$ is called a boundary edge,
the other ones are interior edges. We denote by $V$ and $E$ the numbers of
vertices and edges, by $E_\partial$ the number of boundary edges, and by
$e_i$ the number of edges contained in $\partial V_i$. Each interior edge
lies on the boundary of exactly two cells, and each boundary edge on the
boundary of exactly one cell. Moreover, each interior side of $V_i$ 
corresponds to exactly one edge, while the boundary sides of $V_i$ 
are the union of at least one edge. Therefore
\begin{equation}\label{e:count1}
\sum_{i=1}^mk_i\le\sum_{i=1}^me_i=2E-E_\partial .
\end{equation}
Every vertex of $G$ has degree at least $3$, except possibly the $k_0$
corners of $\Omega$, which have degree at least $2$: an interior vertex is
the common point of at least three cells, and a vertex on $\partial\Omega$
which is not a corner is the endpoint of an interior edge and of two boundary
edges. Since each corner of $\Omega$ is a vertex, $E_\partial\ge k_0$.
Summing the degrees and using Euler's formula for the connected 
planar graph
$G$, which has $m+1$ faces (the cells and the exterior of $\Omega$),
\begin{equation}\label{e:count2}
2E\ge3V-k_0,
\qquad
V-E+m=1 .
\end{equation}
Eliminating $V$ we get $E\le3m-3+k_0$, and with \eqref{e:count1}
\begin{equation}\label{e:count3}
\sum_{i=1}^mk_i\le 6m-6+2k_0-E_\partial\le6m-6+k_0\le6m .
\end{equation}

\emph{Estimate of $\cI$.} By Proposition~\ref{p:polygon} applied 
to each cell $\overline{V_i}$ (recall that $x_i\in\overline{V_i}$), the 
Cauchy--Schwarz inequality,
$\sum_i|V_i|=|\Omega|$, Jensen's inequality for the concave function $\psi$
and its monotonicity together with \eqref{e:count3},
\begin{align}
\cI(X) & =\sum_{i=1}^m\int_{V_i}\frac{\d y}{|y-x_i|}
\le\sum_{i=1}^m\Gamma_{k_i}|V_i|^{1/2}
\le|\Omega|^{1/2}\Big(\sum_{i=1}^m\psi(k_i)\Big)^{1/2}\notag\\
&\le|\Omega|^{1/2}\Big(m\,\psi\Big(\frac1m\sum_{i=1}^{m}k_i\Big)\Big)^{1/2}
\le|\Omega|^{1/2}\big(m\,\psi(6)\big)^{1/2}=\Gamma_6\sqrt{|\Omega|\,m}.\label{e:exact-chain}
\end{align}
The equivalent statement for $\cE$ follows from
$\cE(X)=4|\Omega|-2(|\Omega|/(\pi m))^{1/2}\cI(X)$.

\emph{Equality case.} If $m=1$, then $V_1=\Omega$ and the claim follows from
the equality case in Proposition~\ref{p:polygon}. Let $m\ge2$; we show that
$\sum_ik_i<6m$, which gives a strict inequality in the last step of
\eqref{e:exact-chain} by the strict monotonicity of $\psi$. By
\eqref{e:count3}, equality $\sum_ik_i=6m$ would require $k_0=6$,
$E_\partial=k_0$ (the only vertices on $\partial\Omega$ are the corners) and
equality in \eqref{e:count2} (every corner has degree exactly $2$, that is,
no interior edge ends at a corner). In other words, no interior edge could
have an endpoint on $\partial\Omega$. This is impossible: let $V_1$ be a
cell containing a corner of $\Omega$ in its closure. Since $m\ge2$ and every
cell has nonempty interior, $V_1\neq\overline\Omega$, so that $\partial V_1$
is not contained in $\partial\Omega$; following the closed polygonal curve
$\partial V_1$ from the corner, we find a vertex on $\partial\Omega$ at which
a boundary edge is followed by an interior edge.
\end{proof}

\begin{remark}[Flat tori]\label{r:tori}
The same argument applies to configurations on a flat torus
$\mathbb T=\R^2/\mathcal L$, provided the Voronoi cells lift to convex
polygons forming a cell decomposition of $\mathbb T$, as in
\cite{JaoPromislowSottile_PD2023}. Since the torus has Euler characteristic
zero, Euler's formula now reads $V-E+m=0$; there are no boundary edges and
all vertices have degree at least $3$, so that $2E\ge3V=3(E-m)$ and
$\sum_ik_i\le2E\le6m$. The chain \eqref{e:exact-chain} then gives
$\cI(X)\le\Gamma_6\sqrt{|\mathbb T|\,m}$. In contrast with the case of
polygons, equality is now possible: it holds if and only if all $k_i$ are
equal to $6$, all $|V_i|$ are equal (equality in Cauchy--Schwarz) and each
$V_i$ is a regular hexagon centered at $x_i$ (Proposition~\ref{p:polygon}),
i.e., if and only if the Voronoi tessellation consists of congruent regular
hexagons centered at the sites. This extends the lower bound of
\cite[Theorem~1]{JaoPromislowSottile_PD2023}, proved there for periodic
rectangles, to arbitrary flat tori, and characterizes the equality case,
whereas \cite{JaoPromislowSottile_PD2023} shows that equality is attained by
the regular hexagonal tessellation when the latter exists.
\end{remark}

\begin{remark}
In the language of quantization, Theorem~\ref{t:exact} is the analogue of
Fejes T\'oth's inequality \cite{FejesToth_1953,Gruber_AM1999} for the
singular moment $f(t)=-1/t$ (see also Theorem~\ref{t:general-exact} below).
The advantage of the proof above is that it provides the quantitative
information (Proposition~\ref{p:polygon}(ii) and the strict concavity of
$\psi$) that we use in Sections~\ref{s:minimizers} and~\ref{s:crystal}.
\end{remark}

\section{Minimizers in general domains}\label{s:minimizers}
In a general domain the exact tessellation by regular hexagons is not
available, and the argument of Theorem~\ref{t:exact} breaks down at the
boundary: the cells touching $\partial\Omega$ are not controlled by
Proposition~\ref{p:polygon}, and they spoil the Euler count. The aim of this
section is to show that, for a minimizer, these effects are confined to a
boundary layer containing $O(\sqrt m)$ cells. To this end we first establish
that minimizers are uniformly spread at the natural scale $m^{-1/2}$ (covering
radius, areas of the cells, separation of the sites); this is obtained by
comparing a minimizer with competitors in which one point is moved. The
asymptotics of the minimal energy then follow from the argument of
Theorem~\ref{t:exact}, applied to the interior cells only.

Throughout this section $\Omega\subset\R^2$ is a bounded open set and
$X_m=\{x_1,\dots,x_m\}$ denotes a minimizer of $\cE_m(\Omega)$, equivalently a
maximizer of $\cI_m(\Omega)$, which exists by Lemma~\ref{l:existence}; its
Voronoi cells are denoted by $V_1,\dots,V_m$. We assume that $\Omega$
satisfies the following two conditions:
\begin{itemize}
	\item[($\Omega_1$)] There is $c_\Omega>0$ such that $|B(z,r)\cap\Omega|\ge c_\Omega r^2$ for every $z\in\overline\Omega$ and $0<r\leq 4\diam
	(\Omega)$.
	\item[($\Omega_2$)] There is $C_\Omega>0$ such that $|\{y\in\Omega:\
	\dist(y,\partial\Omega)\le\tau\}|\le C_\Omega\tau$ for every $\tau>0$.
\end{itemize}
Condition $(\Omega_1)$ says that $\Omega$ has no outward cusps, so that a
point added near the boundary still gains a definite amount of energy;
condition $(\Omega_2)$ says that the boundary layers of $\Omega$ have area
proportional to their width. Both are satisfied by bounded Lipschitz
domains and, as we now check, by convex sets. In the rest of the section,
$C$ and $c$ denote positive constants depending only on $\Omega$, whose
value may change from line to line.

\begin{proposition}
	Every bounded open convex set $\Omega\subset\R^2$ satisfies $(\Omega_1)$
	and $(\Omega_2)$.
\end{proposition}

\begin{proof}
	Fix $x_0\in\Omega$ and $\rho_0>0$ with $B(x_0,\rho_0)\subset\Omega$. Both
	properties follow by comparing $\Omega$ with suitable homothetic copies of
	this disk and of $\Omega$ itself.

	$(\Omega_1)$ Let $z\in\overline\Omega$, $0<r\le 4\diam(\Omega)$ and
	$\lambda:=r/(4\diam(\Omega))\in(0,1]$. The disk
	$$K:=(1-\lambda)z+\lambda B(x_0,\rho_0)=B((1-\lambda)z+\lambda x_0,\lambda
	\rho_0)$$ is contained in $\overline\Omega$ by convexity. Moreover,
	$K\subset B(z,r)$, because every $y\in K$ can be written as
	$y=(1-\lambda)z+\lambda w$ with $w\in B(x_0,\rho_0)\subset\Omega$, so that
	$|y-z|=\lambda|z-w|\le\lambda\diam(\Omega)=r/4$. Hence
	$|B(z,r)\cap\Omega|\ge|K|=\pi\lambda^2\rho_0^2=c_\Omega r^2$ with
	$c_\Omega:=\pi\rho_0^2/(16\diam(\Omega)^2)$.

	$(\Omega_2)$ If $\tau\ge\rho_0$ the claim holds with
	$C_\Omega:=2|\Omega|/\rho_0$, since the left-hand side is at most $|\Omega|$.
	Let $\tau<\rho_0$, $\lambda:=\tau/\rho_0$, and consider the shrunk copy
	$$\Omega^{(\tau)}:=x_0+(1-\lambda)(\Omega-x_0).$$
	We claim that every point of $\Omega^{(\tau)}$ has distance at least $\tau$
	from $\partial\Omega$. Indeed, if $p=x_0+(1-\lambda)(x-x_0)$ with
	$x\in\Omega$ and $|v|<\tau$, then
	$p+v=(1-\lambda)x+\lambda(x_0+v/\lambda)\in\Omega$ by convexity, since
	$|v/\lambda|<\rho_0$; that is, $B(p,\tau)\subset\Omega$. Hence
	\[
	\big|\{y\in\Omega:\ \dist(y,\partial\Omega)<\tau\}\big|
	\le|\Omega|-|\Omega^{(\tau)}|=\big(1-(1-\lambda)^2\big)|\Omega|
	\le\frac{2|\Omega|}{\rho_0}\,\tau .
	\]
	Since $\{\dist(\cdot,\partial\Omega)\le\tau\}\subset\{\dist(\cdot,\partial\Omega)<\tau'\}$
	for every $\tau'>\tau$, letting $\tau'\downarrow\tau$ we obtain
	$(\Omega_2)$ with $C_\Omega:=2|\Omega|/\rho_0$.
\end{proof}

\subsection{Gain and loss under local modifications}
All the properties of minimizers proved below are obtained by the same
mechanism: we remove a point from $X_m$ and add a new one elsewhere, and
compare the loss due to the removal with the gain due to the addition. The
next lemma quantifies these two effects for an arbitrary finite set $Y$.

\begin{lemma}\label{l:gainloss}
Let $Y\subset\overline\Omega$ be a finite set.
\begin{itemize}
\item[(i)] (Loss) For every $x\in Y$, denoting by $V_x$ its Voronoi cell in
$Y$,
\[
0\le\cI(Y)-\cI(Y\setminus\{x\})\le\int_{V_x}\frac{\d y}{|y-x|}
\le2\sqrt{\pi|V_x|}.
\]
\item[(ii)] (Gain) If $z\in\overline\Omega$ and $\dist(z,Y)\ge R$, with
$0<R\leq 4 \diam(\Omega)$, then $\cI(Y\cup\{z\})-\cI(Y)\ge c_1R$, with
$c_1:=c_\Omega/6$.
\item[(iii)] (Poor cell) There is $x\in Y$ with
$\int_{V_x}|y-x|^{-1}\d y\le2\sqrt{\pi|\Omega|/\#Y}$.
\end{itemize}
\end{lemma}

\begin{proof}
(i) Removing $x$ can only increase the distance from $Y$, so the integrand
of $\cI(Y)-\cI(Y\setminus\{x\})$, namely
$\dist(y,Y)^{-1}-\dist(y,Y\setminus\{x\})^{-1}$, is nonnegative. Outside
$V_x$ (up to a null set) the closest point of $Y$ is not $x$, so the
integrand vanishes; on $V_x$ it is bounded by $\dist(y,Y)^{-1}=|y-x|^{-1}$.
The last inequality is Proposition~\ref{p:disk}.

(ii) Adding $z$ produces a gain at least in the disk $B(z,R/4)$, where the
new point is much closer than the old ones. Precisely, for $y\in
B(z,R/4)\cap\Omega$ we have $\dist(y,Y\cup\{z\})\le|y-z|<R/4$ and
$$\dist(y,Y)\ge \dist(z,Y)-|y-z|\ge3R/4.$$ Since the integrand is
nonnegative everywhere, by $(\Omega_1)$ (note that $R/4\le4\diam(\Omega)$)
\[
\cI(Y\cup\{z\})-\cI(Y)\ge\int_{B(z,R/4)\cap\Omega}\Big(\frac4R-\frac4{3R}
\Big)\, \d y\ge\frac{8}{3R}\,c_\Omega\frac{R^2}{16}=\frac{c_\Omega}{6}R.
\]

(iii) By Proposition~\ref{p:disk} and the Cauchy--Schwarz inequality,
$$\sum_{x\in Y}\int_{V_x}\frac{\d y}{|y-x|}\le2\sqrt\pi\sum_{x\in Y}|V_x|^{1/2}\le
2\sqrt{\pi|\Omega|\,\#Y},$$ and the minimum over $x\in Y$ does not exceed
the average.
\end{proof}

\subsection{Uniform distribution of minimizers}

We now show that the sites of a minimizer are uniformly distributed in
$\Omega$ at the scale $m^{-1/2}$. We start with the covering radius: if some
point of $\Omega$ were far from all sites, it would be convenient to move
there the site with the poorest cell.

\begin{proposition}[Covering]\label{p:covering}
For any minimizer $X_m$ we have
\[
R_m:=\sup_{y\in\Omega}\dist(y,X_m)\le C_1m^{-1/2},
\]
where $C_1:=2\sqrt{\pi|\Omega|}/c_1$ and $c_1$ is the constant in
Lemma~\ref{l:gainloss}. In particular,
$V_i\subset \overline B(x_i,C_1m^{-1/2})$ for every $i$.
\end{proposition}

\begin{proof}
By compactness there is $z\in\overline\Omega$ with $\dist(z,X_m)=R_m$. By
Lemma~\ref{l:gainloss}(iii) there is $j$ with
$$\int_{V_j}\frac{\d y}{|y-x_j|}\le2\sqrt{\frac{\pi|\Omega|}{m}}.$$
We compare $X_m$ with the configuration $X_m\cup\{z\}\setminus\{x_j\}$,
obtained by moving the site $x_j$ to $z$. Adding $z$ gives, by
Lemma~\ref{l:gainloss}(ii) (applicable since $R_m\le\diam(\Omega)$), a gain
of at least $c_1R_m$. Removing $x_j$ from $Y:=X_m\cup\{z\}$ gives, by
Lemma~\ref{l:gainloss}(i), a loss of at most
$\int_{V_j^Y}|y-x_j|^{-1}\d y$, where $V_j^Y\subset V_j$ is the cell of
$x_j$ in $Y$. Hence
\[
\cI\big(X_m\cup\{z\}\setminus\{x_j\}\big)-\cI(X_m)\ge c_1R_m-
2\sqrt{\frac{\pi|\Omega|}{m}}.
\]
By maximality of $X_m$ the left-hand side is nonpositive, whence the claim.
Finally, for every $i=1, \ldots, m$ and every $y\in V_i$ we have
$|y-x_i|=\dist(y,X_m)\le R_m$.
\end{proof}

As a consequence, every Voronoi cell of a minimizer has area of order
$m^{-1}$. The upper bound is immediate from the covering property; the lower
bound follows from the fact that a site with a too small cell contributes
little, and it is convenient to move it to a region far from the other sites.

\begin{proposition}[Area of the cells]\label{p:area}
There are constants $c_A, C_A>0$, depending only on $\Omega$, such that
$c_A\,m^{-1}\le|V_i|\le C_A\,m^{-1}$ for every $i=1,\dots,m$.
\end{proposition}

\begin{proof}
The upper bound follows from Proposition~\ref{p:covering} with
$C_A:=\pi C_1^2$. For the lower bound fix $i$ and let
$\rho:=(|\Omega|/(2\pi))^{1/2}$. The $m-1$ disks $B(x_j,\rho m^{-1/2})$,
$j\neq i$, have total area less than $\pi\rho^2=|\Omega|/2$, so they cannot
cover $\Omega$: there is $z\in\Omega$ with $\dist(z,X_m\setminus\{x_i\})\ge\rho
m^{-1/2}$. We move $x_i$ to $z$. Writing $Y=X_m\setminus\{x_i\}$ and using
Lemma~\ref{l:gainloss}(ii) for the addition of $z$ to $Y$ and
Lemma~\ref{l:gainloss}(i) for the removal of $x_i$ from $X_m$,
\[
0\ge\cI\big(Y\cup\{z\}\big)-\cI(X_m)
=\big[\cI(Y\cup\{z\})-\cI(Y)\big]-\big[\cI(X_m)-\cI(Y)\big]
\ge c_1\rho\,m^{-1/2}-2\sqrt{\pi|V_i|},
\]
where the first inequality is the maximality of $X_m$. Therefore
$|V_i|\ge c_1^2\rho^2/(4\pi m)$, and the claim holds with
$c_A:=c_1^2|\Omega|/(8\pi^2)$.
\end{proof}

The same competitor gives a lower bound on the distance between the sites.
Here the computation is more delicate, because we need to show that the
loss due to the removal of a site $x_j$ is small when $x_j$ is very close to
another site $x_i$: in that case $x_i$ takes over most of the cell of $x_j$.

\begin{proposition}[Separation]\label{p:separation}
There are constants $c_S,C_S>0$, depending only on $\Omega$, such that
$c_S\,m^{-1/2}\le\min_{i\neq j}|x_i-x_j|\le C_S\,m^{-1/2}$ for $m\ge2$.
\end{proposition}

\begin{proof}
\emph{Upper bound.} This holds for every configuration. If $s:=\min_{i\neq
j}|x_i-x_j|$, the disks $B(x_i,s/2)$ are pairwise disjoint and, by
$(\Omega_1)$ (note that $s\le\diam(\Omega)$),
$$|\Omega|\ge\sum_{i=1}^m|B(x_i,s/2)\cap\Omega|\ge
mc_\Omega\frac{s^2}{4},$$
so that $s\le C_Sm^{-1/2}$ with $C_S:=2(|\Omega|/c_\Omega)^{1/2}$.

\emph{Lower bound: the loss.} Let $x_i\neq x_j$ and $s:=|x_i-x_j|$. Since
$\dist(y,X_m\setminus\{x_j\})\le|y-x_i|$ and $V_j\subset \overline B(x_j,R)$
with $R:=C_1m^{-1/2}$ (Proposition~\ref{p:covering}), the loss caused by
the removal of $x_j$ satisfies
\begin{align*}
\Delta_j&:=\cI(X_m)-\cI(X_m\setminus\{x_j\})
=\int_{V_j}\left(\frac{1}{|y-x_j|}-\frac{1}{\dist(y,X_m\setminus\{x_j\})}\right)\d y\\
&\le\int_{B(x_j,R)}\left(\frac{1}{|y-x_j|}-\frac{1}{|y-x_i|}\right)_+\d y.
\end{align*}
If $2s\ge R$ there is nothing to prove, so we assume $2s<R$. Up to a rigid
motion, $x_j=0$ and $x_i=se_1$. We split the last integral into the disk
$B(0,2s)$, where we simply bound the integrand by $|y|^{-1}$, and the
annulus $2s\le|y|<R$, where the two terms almost cancel. The first part
equals $\int_{B(0,2s)}|y|^{-1}\d y=4\pi s$. In the annulus, for $t\in[0,1]$
we have $|y-tse_1|\ge|y|-s\ge|y|/2$, hence, by the fundamental theorem of
calculus applied to $t\mapsto|y-tse_1|^{-1}$,
\[
\Big|\frac{1}{|y|}-\frac{1}{|y-se_1|}\Big|\le\int_0^1\frac{s}{|y-tse_1|^{2}}\,\d t\le
\frac{4s}{|y|^{2}}.
\]
Therefore
\[
\Delta_j\le4\pi s+\int_{2s\le|y|<R}\frac{4s}{|y|^2}\,\d y
=4\pi s\Big(1+2\log\frac{R}{2s}\Big).
\]

\emph{Lower bound: the gain.} As in the proof of Proposition~\ref{p:area},
there is $z\in\Omega$ with $\dist(z,X_m\setminus\{x_j\})\ge\rho m^{-1/2}$,
and by Lemma~\ref{l:gainloss}(ii) and the maximality of $X_m$,
\[
c_1\rho\, m^{-1/2}\le\cI\big(X_m\setminus\{x_j\}\cup\{z\}\big)-\cI\big(X_m\setminus\{x_j\}\big)
\le\cI(X_m)-\cI\big(X_m\setminus\{x_j\}\big)=\Delta_j .
\]

\emph{Conclusion.} Writing $s=\varepsilon m^{-1/2}$, the two bounds give
$$c_1\rho\le4\pi\varepsilon\Big(1+2\log\frac{C_1}{2\varepsilon}\Big).$$ The
right-hand side tends to $0$ as $\varepsilon\to0$, so this inequality fails
for $\varepsilon$ smaller than a constant $c_S>0$ depending only on
$\Omega$. Hence $s\ge c_Sm^{-1/2}$.
\end{proof}

\subsection{Boundary cells and number of sides}
We now control the cells that are not covered by the argument of
Theorem~\ref{t:exact}. We say that $V_i$ is a \emph{boundary cell} if
$\overline{V_i}\cap\partial\Omega\neq\emptyset$, and an \emph{interior cell}
otherwise. Let $b_m$ be the number of boundary cells and
$\mathcal G_m:=\{i:\ \overline{V_i}\cap\partial\Omega=\emptyset\}$ the set of
indices of interior cells.

An interior cell coincides with the Voronoi cell $W_i$ of $x_i$ in the whole
plane, and is therefore a convex polygon containing its site. Indeed, $x_i$
belongs to $\overline{V_i}$ and not to $\partial\Omega$, hence to $\Omega$;
if $W_i$ contained a point $p\notin\Omega$, the segment $[x_i,p]\subset W_i$
would meet $\partial\Omega$ at a first point, which would be a limit of
points of $[x_i,p]\cap\Omega\subset V_i$, contradicting
$\overline{V_i}\cap\partial\Omega=\emptyset$. Thus $W_i\subset\Omega$ and
$V_i=W_i$. For $i\in\mathcal G_m$ we denote by $k_i\ge3$ the number of sides
of $V_i$.

The next two propositions show that boundary cells are few, and that the
interior cells have on average at most six sides, up to a small error.

\begin{proposition}[Boundary cells]\label{p:boundary}
$b_m\le C\sqrt m$ and $\#\mathcal G_m\ge m-C\sqrt m$. Moreover
$\sum_{i\notin\mathcal G_m}|V_i|\le Cm^{-1/2}$.
\end{proposition}

\begin{proof}
The idea is that boundary cells lie in a thin layer along $\partial\Omega$,
which can only contain few cells of area of order $m^{-1}$. If $V_i$ is a
boundary cell, let $z\in\overline{V_i}\cap\partial\Omega$. For every $y\in
V_i$, by Proposition~\ref{p:covering},
$$\dist(y,\partial\Omega)\le|y-z|\le|y-x_i|+|x_i-z|\le2C_1m^{-1/2}.$$
Hence the boundary cells are contained in a layer of width $2C_1m^{-1/2}$,
whose area is at most $2C_\Omega C_1m^{-1/2}$ by $(\Omega_2)$. This proves
the last claim. Since each cell has area at least $c_Am^{-1}$
(Proposition~\ref{p:area}), we get $b_m\le2C_\Omega C_1c_A^{-1}\sqrt m$, and
$\#\mathcal G_m=m-b_m$.
\end{proof}

\begin{proposition}[Mean number of sides]\label{p:sides}
For $m\ge3$ we have $\sum_{i\in\mathcal G_m}k_i\le6m-12$. In particular, for
$m$ large enough,
\[
\frac{1}{\#\mathcal G_m}\sum_{i\in\mathcal G_m}k_i\le6+Cm^{-1/2}.
\]
\end{proposition}

\begin{proof}
Consider the graph whose vertices are the sites, and in which $x_i$ and $x_j$
are joined by a segment if $V_i$ and $V_j$ share a side (i.e., a segment of
positive length). This is a subgraph of the Delaunay graph of $X_m$ in the
whole plane, hence a planar graph with straight edges. Denoting by $E$ its
number of edges, Euler's formula and the fact that every face of a simple
planar graph with at least three vertices is bounded by at least three edges
give $E\le3m-6$. Each side of an interior cell is shared with exactly one
neighboring cell (two sides of a convex polygon cannot lie on the same
bisector), so the number of sides of an interior cell equals its number of
neighbors. Hence $\sum_{i\in\mathcal G_m}k_i\le2E\le6m-12$. For the second
claim we use Proposition~\ref{p:boundary}: if $m$ is so large that $C\sqrt
m\le m/2$, then
\[
\frac{1}{\#\mathcal G_m}\sum_{i\in\mathcal G_m}k_i\le\frac{6m}{m-C\sqrt m}
\le6+\frac{12C}{\sqrt m}.\qedhere
\]
\end{proof}

The concavity of $\psi$ converts the bound on the average number of sides
into a bound on the sum of the constants $\Gamma_{k_i}^2$, which is the form
in which it enters the estimates of $\cI$.

\begin{lemma}\label{l:jensen}
$\sum_{i\in\mathcal G_m}\Gamma_{k_i}^2\le m\,\Gamma_6^2+C\sqrt m$.
\end{lemma}

\begin{proof}
Recall that $\Gamma_k^2=\psi(k)$. By Jensen's inequality for the concave
function $\psi$ of Lemma~\ref{l:psi}, its monotonicity and positivity,
Proposition~\ref{p:sides}, and finally the concavity inequality
$\psi(6+t)\le\psi(6)+\psi'(6)t$,
\[
\sum_{i\in\mathcal G_m}\psi(k_i)\le\#\mathcal G_m\,\psi\Big(\frac{1}
{\#\mathcal G_m}\sum_{i\in\mathcal G_m}k_i\Big)
\le m\,\psi\big(6+Cm^{-1/2}\big)\le m\,\psi(6)+C\psi'(6)\sqrt m.
\]
For the finitely many small values of $m$ not covered by
Proposition~\ref{p:sides}, the claim holds trivially by enlarging $C$,
since $\psi(k_i)\le\lim_{k\to\infty}\psi(k)=4\pi$ by
Proposition~\ref{p:disk}.
\end{proof}

\subsection{Asymptotics of the minimal energy}

We are now in a position to compute the minimal energy up to an error of
the order of the boundary layer. The upper bound on $\cI_m(\Omega)$ is the
argument of Theorem~\ref{t:exact} applied to the interior cells, the boundary
cells being estimated by Proposition~\ref{p:disk}; the lower bound is
obtained with a portion of the hexagonal lattice.

\begin{theorem}\label{t:energy}
Let $\Omega\subset\R^2$ be a bounded open set satisfying $(\Omega_1)$ and
$(\Omega_2)$. Then, as $m\to\infty$,
\[
\cI_m(\Omega)=\Gamma_6\sqrt{|\Omega|\,m}+O(1),
\qquad
\cE_m(\Omega)=|\Omega|\Big(4-\frac{2\Gamma_6}{\sqrt\pi}\Big)+O(m^{-1/2}).
\]
\end{theorem}

\begin{proof}
The second statement follows from the first and from
$\cE(X)=4|\Omega|-2(|\Omega|/(\pi m))^{1/2}\cI(X)$.

\emph{Upper bound.} Let $X_m$ be a maximizer. By
Proposition~\ref{p:polygon}, the Cauchy--Schwarz inequality and
Lemma~\ref{l:jensen}, the interior cells contribute
\begin{align*}
\sum_{i\in\mathcal G_m}\int_{V_i}\frac{\d y}{|y-x_i|}&
\le\sum_{i\in\mathcal G_m}\Gamma_{k_i}|V_i|^{1/2}
\le|\Omega|^{1/2}\Big(\sum_{i\in\mathcal G_m}\Gamma_{k_i}^2\Big)^{1/2}\\
&\le|\Omega|^{1/2}\big(m\Gamma_6^2+C\sqrt m\big)^{1/2}
\le\Gamma_6\sqrt{|\Omega|m}\Big(1+\frac{C}{\sqrt m}\Big)
=\Gamma_6\sqrt{|\Omega|m}+O(1).
\end{align*}
By Proposition~\ref{p:disk}, the Cauchy--Schwarz inequality and
Proposition~\ref{p:boundary}, the boundary cells contribute
\[
\sum_{i\notin\mathcal G_m}\int_{V_i}\frac{\d y}{|y-x_i|}
\le2\sqrt\pi\Big(b_m\sum_{i\notin\mathcal G_m}|V_i|\Big)^{1/2}
\le C\big(\sqrt m\cdot m^{-1/2}\big)^{1/2}=O(1).
\]
Summing the two contributions gives
$\cI_m(\Omega)=\cI(X_m)\le\Gamma_6\sqrt{|\Omega|m}+O(1)$.

\emph{Lower bound.} We construct a competitor by placing sites on a
hexagonal lattice of the correct density, away from the boundary. Let
$\mathcal A$ be the triangular lattice of the centers of a tiling of the
plane by translates of $H_{|\Omega|/m}$, and let
$\rho_H:=(2|\Omega|/(3\sqrt3))^{1/2}m^{-1/2}$ be the circumradius of
$H_{|\Omega|/m}$. Let
\[
X':=\{a\in\mathcal A\cap\Omega:\ \dist(a,\partial\Omega)\ge2\rho_H\}.
\]
For $p\in X'$ the hexagons $p+H_{|\Omega|/m}\subset \overline B(p,\rho_H)$ are
contained in $\Omega$ and have pairwise disjoint interiors, hence
$\#X'\,|\Omega|/m\le|\Omega|$, that is, $\#X'\le m$. Conversely, these
hexagons cover the set of points far from the boundary: if $y\in\Omega$
with $\dist(y,\partial\Omega)>3\rho_H$ and $p$ is the center of a hexagon of
the tiling containing $y$, then $|p-y|\le\rho_H$, so that $p\in\Omega$ and
$\dist(p,\partial\Omega)\ge \dist(y,\partial\Omega)-\rho_H\ge2\rho_H$, i.e.,
$p\in X'$. By $(\Omega_2)$,
\[
|\Omega|-3C_\Omega\rho_H\le\big|\{y\in\Omega:\ \dist(y,\partial\Omega)>3\rho_H\}\big|
\le\#X'\,\frac{|\Omega|}{m},
\qquad\text{hence}\qquad \#X'\ge m-C\sqrt m .
\]
Complete $X'$ to a configuration $\overline X$ of $m$ distinct points of
$\overline\Omega$. Since $\dist(y,\overline X)\le|y-p|$ for $y\in
p+H_{|\Omega|/m}$, $p\in X'$, the integrand of $\cI$ is positive, and
$\int_{H_t}|y|^{-1}\d y=\Gamma_6t^{1/2}$ for every $t>0$ by scaling,
\[
\cI_m(\Omega)\ge\cI(\overline X)\ge\sum_{p\in X'}\int_{p+H_{|\Omega|/m}}
\frac{\d y}{|y-p|}=\#X'\,\Gamma_6\sqrt{\frac{|\Omega|}{m}}
\ge\Gamma_6\sqrt{|\Omega|m}-C.\qedhere
\]
\end{proof}

\section{Asymptotic crystallization}\label{s:crystal}

In this section we prove that almost all the cells of a minimizer are close
to regular hexagons of the correct size. The proof is a refinement of the
upper bound in Theorem~\ref{t:energy}. Since the upper and lower bounds for
$\cI_m(\Omega)$ coincide up to $O(1)$, while $\cI_m(\Omega)$ itself is of
order $\sqrt m$, every inequality used in the upper bound must be almost an
equality, and each of them carries information on the cells:
\begin{itemize}
\item the Jensen inequality for $\psi$ is almost an equality, which forces
almost all interior cells to be hexagons (Lemma~\ref{l:nonhex});
\item the Cauchy--Schwarz inequality is almost an equality, which forces
almost all cells to have area close to $|\Omega|/m$ (Lemma~\ref{l:hexarea});
\item the regular polygon inequality is almost an equality for almost all
cells, which, by the stability in Proposition~\ref{p:polygon}(ii), forces
their shape to be close to a regular hexagon (Lemma~\ref{l:shape}).
\end{itemize}
In each case, the total ``defect'' is $O(1)$, while each bad cell produces a
defect of order $m^{-1/2}$; hence the number of bad cells is $O(\sqrt m)$.

We keep the notation of Section~\ref{s:minimizers}, and we let
$\mathcal H_m:=\{i\in\mathcal G_m:\ k_i=6\}$ be the set of indices of the
interior hexagonal cells. For $i\in\mathcal H_m$ we set
\[
a_i:=\frac{|V_i|}{|\Omega|/m},
\qquad
D_i:=\Gamma_6|V_i|^{1/2}-\int_{V_i}\frac{\d y}{|y-x_i|}\ \ge0,
\qquad
P_i:=\frac{V_i-x_i}{|V_i|^{1/2}} .
\]
Here $a_i$ is the area of $V_i$ relative to the ideal value $|\Omega|/m$; the
quantity $D_i$, which is nonnegative by Proposition~\ref{p:polygon},
measures how far the cell $V_i$ is from realizing the hexagonal optimum; and
$P_i$ is a convex hexagon of unit area containing the origin, which encodes
the shape of $V_i$ as seen from its site. By Proposition~\ref{p:area},
$c\le a_i\le C$.

\begin{theorem}\label{t:crystallization}
Let $\Omega\subset\R^2$ be a bounded open set satisfying $(\Omega_1)$ and
$(\Omega_2)$, and let $X_m$ be a minimizer of $\cE_m(\Omega)$. Then for every
$\varepsilon>0$ there is $C_\varepsilon>0$ such that
\[
\#\Big\{i\in\{1,\dots,m\}:\ \inf_{Q\in SO(2)}\dH\Big(\sqrt{\tfrac{m}{|\Omega|}}
\,(V_i-x_i),\,QH_1\Big)>\varepsilon\Big\}\le C_\varepsilon\sqrt m .
\]
\end{theorem}

The proof is split into several lemmas, following the scheme outlined
above. We first show that the upper bound in Lemma~\ref{l:jensen} is sharp.

\begin{lemma}\label{l:sharp-sum}
$\sum_{i\in\mathcal G_m}\Gamma_{k_i}^2=m\,\Gamma_6^2+O(\sqrt m)$.
\end{lemma}

\begin{proof}
The upper bound is Lemma~\ref{l:jensen}. For the lower bound, recall from
the proof of Theorem~\ref{t:energy} that the boundary cells contribute
$O(1)$ to $\cI(X_m)$, while $\cI(X_m)=\cI_m(\Omega)\ge
\Gamma_6\sqrt{|\Omega|m}-C$. Hence, by Proposition~\ref{p:polygon} and the
Cauchy--Schwarz inequality,
\[
\Gamma_6\sqrt{|\Omega|m}-C\le\sum_{i\in\mathcal G_m}\int_{V_i}
\frac{\d y}{|y-x_i|}\le\sum_{i\in\mathcal G_m}\Gamma_{k_i}|V_i|^{1/2}
\le|\Omega|^{1/2}\Big(\sum_{i\in\mathcal G_m}\Gamma_{k_i}^2\Big)^{1/2}.
\]
Squaring and dividing by $|\Omega|$ gives
$\sum_{\mathcal G_m}\Gamma_{k_i}^2\ge m\Gamma_6^2-C\sqrt m$.
\end{proof}

To exploit the strict concavity of $\psi$ we need to know that the number
of sides ranges in a finite set.

\begin{lemma}\label{l:maxsides}
There is $k_{\max}$, depending only on $\Omega$, such that $3\le k_i\le
k_{\max}$ for every $i\in\mathcal G_m$.
\end{lemma}

\begin{proof}
If $x_j$ is a neighbor of $x_i$ and $y$ is a point of the common side, then
by Proposition~\ref{p:covering}
$|x_i-x_j|\le|x_i-y|+|y-x_j|\le2C_1m^{-1/2}$. By
Proposition~\ref{p:separation}, the disks $B(x_j,\frac{c_S}2m^{-1/2})$
centered at the neighbors of $x_i$ are pairwise disjoint, and they are
contained in $B(x_i,(2C_1+\frac{c_S}2)m^{-1/2})$. Comparing areas,
$k_i\le(4C_1+c_S)^2/c_S^2=:k_{\max}$.
\end{proof}

\begin{lemma}[Few non-hexagonal cells]\label{l:nonhex}
$\#(\mathcal G_m\setminus\mathcal H_m)\le C\sqrt m$. In particular
$\#\mathcal H_m\ge m-C\sqrt m$.
\end{lemma}

\begin{proof}
The point is that each non-hexagonal cell lowers $\sum\psi(k_i)$ by a fixed
amount with respect to its tangent-line approximation at $k=6$. By the
strict concavity of $\psi$, for every integer $k\in[3,k_{\max}]$, $k\neq6$,
we have $\psi(k)<\psi(6)+\psi'(6)(k-6)$. Since there are finitely many such
integers,
\[
\delta:=\min\big\{\psi(6)+\psi'(6)(k-6)-\psi(k):\ k\in\mathbb Z\cap
[3,k_{\max}],\ k\neq6\big\}>0 .
\]
By Lemma~\ref{l:maxsides}, $\psi(k_i)\le\psi(6)+\psi'(6)(k_i-6)-\delta\,\mathbf
1_{\{k_i\neq6\}}$ for every $i\in\mathcal G_m$. Summing over
$i\in\mathcal G_m$, with $t_m:=\#(\mathcal G_m\setminus\mathcal H_m)$, and
using Proposition~\ref{p:sides} to bound the linear
term,
\[
\sum_{i\in\mathcal G_m}\psi(k_i)\le\#\mathcal G_m\,\psi(6)+\psi'(6)\Big(
\sum_{i\in\mathcal G_m}k_i-6\#\mathcal G_m\Big)-\delta t_m
\le m\,\psi(6)+C\sqrt m-\delta t_m.
\]
Comparing with the lower bound in Lemma~\ref{l:sharp-sum} gives $\delta
t_m\le C\sqrt m$. The second claim follows from
Proposition~\ref{p:boundary}.
\end{proof}

From now on we focus on the interior hexagonal cells, which are almost all
the cells. We first show that almost all of them have the correct area.

\begin{lemma}[Areas of the hexagonal cells]\label{l:hexarea}
$\sum_{i\in\mathcal H_m}|V_i|=|\Omega|-O(m^{-1/2})$ and
$\sum_{i\in\mathcal H_m}|V_i|^{1/2}=\sqrt{|\Omega|m}-O(1)$. Moreover, for
every $\varepsilon>0$,
\[
\#\big\{i\in\mathcal H_m:\ |a_i-1|>\varepsilon\big\}\le C_\varepsilon\sqrt m .
\]
\end{lemma}

\begin{proof}
\emph{The cells not in $\mathcal H_m$ are negligible.} By
Proposition~\ref{p:boundary} and Lemma~\ref{l:nonhex}, there are
$O(\sqrt m)$ cells not in $\mathcal H_m$; by Proposition~\ref{p:area}, each
has area $O(m^{-1})$, so their total area is $O(m^{-1/2})$, which gives the
first claim, and by Proposition~\ref{p:disk} their total contribution to
$\cI(X_m)$ is $O(\sqrt m\cdot m^{-1/2})=O(1)$.

\emph{Almost equality in Cauchy--Schwarz.} Hence, by
Theorem~\ref{t:energy}, Proposition~\ref{p:polygon} and the
Cauchy--Schwarz inequality,
\begin{equation}\label{e:hex-chain}
\Gamma_6\sqrt{|\Omega|m}-C\le\sum_{i\in\mathcal H_m}\int_{V_i}
\frac{\d y}{|y-x_i|}\le\Gamma_6\sum_{i\in\mathcal H_m}|V_i|^{1/2}
\le\Gamma_6\Big(\#\mathcal H_m\sum_{i\in\mathcal H_m}|V_i|\Big)^{1/2}\le\Gamma_6\sqrt{|\Omega|m},
\end{equation}
which gives the second claim. In terms of the $a_i$, the first two claims
read $\sum_{\mathcal H_m}a_i=m-O(\sqrt m)$ and $\sum_{\mathcal
H_m}\sqrt{a_i}=m-O(\sqrt m)$, while $\#\mathcal H_m\le m$ and
$\sum_{\mathcal H_m}a_i\le m$. Therefore
\[
\sum_{i\in\mathcal H_m}\big(\sqrt{a_i}-1\big)^2
=\sum_{\mathcal H_m}a_i+\#\mathcal H_m-2\sum_{\mathcal H_m}\sqrt{a_i}
\le C\sqrt m .
\]
\emph{Counting.} Since $a_i\le C$, we have $|a_i-1|=|\sqrt{a_i}-1|(\sqrt{a_i}+1)
\le C|\sqrt{a_i}-1|$, so that $|a_i-1|>\varepsilon$ implies
$(\sqrt{a_i}-1)^2>\eta_\varepsilon:=\varepsilon^2/C^2$. By the previous
estimate there are at most $C\sqrt m/\eta_\varepsilon$ such indices.
\end{proof}

Next, the deficits $D_i$ are small for almost all hexagonal cells.

\begin{lemma}[Total deficit]\label{l:deficit}
$\sum_{i\in\mathcal H_m}D_i\le C$. Consequently, for every $\delta>0$,
\[
\#\big\{i\in\mathcal H_m:\ D_i>\delta\,\Gamma_6|V_i|^{1/2}\big\}
\le\frac{C}{\delta}\sqrt m .
\]
\end{lemma}

\begin{proof}
By the definition of $D_i$ and \eqref{e:hex-chain},
\[
\sum_{\mathcal H_m}D_i=\Gamma_6
\sum_{\mathcal H_m}|V_i|^{1/2}-\sum_{\mathcal H_m}\int_{V_i}\frac{\d y}{|y-x_i|}\le
\Gamma_6\sqrt{|\Omega|m}-\big(\Gamma_6\sqrt{|\Omega|m}-C\big)=C .
\]
For the second claim, if $D_i>\delta\Gamma_6|V_i|^{1/2}$, then
$D_i>\delta\Gamma_6c_A^{1/2}m^{-1/2}$ by Proposition~\ref{p:area}. Since the
$D_i$ are nonnegative and their sum is at most $C$, the number of such
indices is at most $C\sqrt m/(\delta\Gamma_6c_A^{1/2})$.
\end{proof}

To translate the smallness of the deficit into information on the shape, we
pass to the normalized cells $P_i$, to which the stability statement of
Proposition~\ref{p:polygon}(ii) applies, provided they are uniformly
non-degenerate.

\begin{lemma}[Normalized cells]\label{l:normalized}
For $i\in\mathcal H_m$,
\[
\frac{D_i}{\Gamma_6|V_i|^{1/2}}=1-\frac{1}{\Gamma_6}\int_{P_i}\frac{\d z}{|z|}.
\]
Moreover, there are $0<r<R$, depending only on $\Omega$, such that
$B(0,r)\subset P_i\subset B(0,R)$ for every $i\in\mathcal H_m$ and every $m$.
\end{lemma}

\begin{proof}
The identity follows from the change of variables $y=x_i+|V_i|^{1/2}z$, for
which $\d y=|V_i|\,\d z$ and $|y-x_i|=|V_i|^{1/2}|z|$, so that
$\int_{V_i}|y-x_i|^{-1}\d y=|V_i|^{1/2}\int_{P_i}|z|^{-1}\d z$.

\emph{Outer radius.} By Propositions~\ref{p:covering} and~\ref{p:area},
$P_i\subset \overline B(0,C_1m^{-1/2}|V_i|^{-1/2})\subset B(0,R)$ for any
$R>C_1c_A^{-1/2}$.

\emph{Inner radius.} By Proposition~\ref{p:separation}, every point of
$B(x_i,\frac{c_S}2m^{-1/2})\cap\Omega$ is closer to $x_i$ than to any other
site, hence belongs to $V_i$. The disk $B(x_i,\frac{c_S}2m^{-1/2})$ cannot
meet $\partial\Omega$: a point of $\partial\Omega$ in the disk would be a
limit of points of $\Omega$ in the disk, hence of points of $V_i$, which
contradicts $\overline{V_i}\cap\partial\Omega=\emptyset$. Since the disk is
connected and contains $x_i\in\Omega$, it is contained in $\Omega$, and
therefore in $V_i$. By Proposition~\ref{p:area} we conclude that
$B(0,r)\subset P_i$ with $r:=\frac{c_S}{2}C_A^{-1/2}$.
\end{proof}

\begin{lemma}[Stability, reformulated]\label{l:qstab}
Let $0<r<R$. For every $\varepsilon>0$ there is $\delta>0$ such that, if $P$
is a convex hexagon with $|P|=1$, $B(0,r)\subset P\subset B(0,R)$ and
$\Gamma_6-\int_P|z|^{-1}\d z\le\delta$, then $\inf_{Q\in
SO(2)}\dH(P,QH_1)\le\varepsilon$.
\end{lemma}

\begin{proof}
Otherwise there would be $\varepsilon_0>0$ and hexagons $P_n$ as in the
statement with $\Gamma_6-\int_{P_n}|z|^{-1}\d z\le1/n$, hence
$\int_{P_n}|z|^{-1}\d z\to\Gamma_6$, and $\inf_Q\dH(P_n,QH_1)\ge
\varepsilon_0$. Since $H_1$ is a rotation of $M_6$, this contradicts
Proposition~\ref{p:polygon}(ii).
\end{proof}

Combining the bound on the deficits with the stability, we obtain that
almost all normalized hexagonal cells are close to $H_1$ up to rotations.

\begin{lemma}\label{l:shape}
For every $\varepsilon>0$,
$\#\{i\in\mathcal H_m:\ \inf_{Q\in SO(2)}\dH(P_i,QH_1)>\varepsilon\}\le
C_\varepsilon\sqrt m$.
\end{lemma}

\begin{proof}
Let $r,R$ be as in Lemma~\ref{l:normalized} and let $\delta$ be given by
Lemma~\ref{l:qstab}. If $\inf_Q\dH(P_i,QH_1)>\varepsilon$, then
$\Gamma_6-\int_{P_i}|z|^{-1}\d z>\delta$, that is, by
Lemma~\ref{l:normalized}, $D_i>(\delta/\Gamma_6)\,\Gamma_6|V_i|^{1/2}$. By
Lemma~\ref{l:deficit} (with $\delta/\Gamma_6$ in place of $\delta$), the
number of such indices is at most $C\Gamma_6\sqrt m/\delta$.
\end{proof}

It remains to undo the normalization: the rescaled cells in
Theorem~\ref{t:crystallization} are $\widehat V_i:=\sqrt{m/|\Omega|}\,(V_i-x_i)
=\sqrt{a_i}\,P_i$, and they are close to $H_1$ when both the shape $P_i$
and the area ratio $a_i$ are close to the ideal ones.

\begin{lemma}\label{l:rescale}
For every $\varepsilon>0$ there is $\eta>0$ such that, if
$i\in\mathcal H_m$, $\inf_Q\dH(P_i,QH_1)\le\eta$ and $|\sqrt{a_i}-1|\le\eta$,
then $\inf_Q\dH(\widehat V_i,QH_1)\le\varepsilon$.
\end{lemma}

\begin{proof}
If $K$ is a compact set and $s>0$, then
$\dH(sK,K)\le|s-1|\sup_{z\in K}|z|$, since every point $z\in K$ is at
distance $|s-1||z|$ from $sz\in sK$, and vice versa. Let $Q^*$ be a rotation with
$\dH(P_i,Q^*H_1)\le\eta$ (the infimum is attained by compactness of
$SO(2)$), and recall that $\sqrt{a_i}\le C$. By the triangle inequality and the
homogeneity of the Hausdorff distance,
\begin{align*}
\dH(\widehat V_i,Q^*H_1)&\le\dH(\sqrt{a_i}P_i,\sqrt{a_i}Q^*H_1)+\dH(\sqrt{a_i}Q^*H_1,Q^*H_1)\\
&\le C\eta+\eta\sup_{z\in H_1}|z|,
\end{align*}
and it suffices to choose $\eta$ small.
\end{proof}

\begin{proof}[Proof of Theorem~\ref{t:crystallization}]
Fix $\varepsilon>0$ and let $\eta$ be given by Lemma~\ref{l:rescale}. By
Lemma~\ref{l:rescale}, an index $i$ can belong to the set in the statement
only if it belongs to one of the following classes: (a) $i\notin\mathcal
G_m$; (b) $i\in\mathcal G_m\setminus\mathcal H_m$; (c) $i\in\mathcal H_m$
and $|\sqrt{a_i}-1|>\eta$; (d) $i\in\mathcal H_m$ and
$\inf_Q\dH(P_i,QH_1)>\eta$. 
All the classes have $O(\sqrt m)$ elements:
the first two in view of Proposition~\ref{p:boundary} and Lemma~\ref{l:nonhex}; the third class by Lemma~\ref{l:hexarea} (since $|\sqrt{a_i}-1|>\eta$ implies $|a_i-1|=|\sqrt{a_i}-1|(\sqrt{a_i}+1)>\eta$), and finally the fourth one because of Lemma~\ref{l:shape}.
\end{proof}

\begin{remark}
The dependence of $C_\varepsilon$ on $\varepsilon$ is not explicit, because
the stability in Proposition~\ref{p:polygon}(ii) is obtained by compactness.
A quantitative version of Proposition~\ref{p:polygon}(ii), for instance
$\Gamma_6-\int_P|z|^{-1}\d z\ge c\inf_Q\dH(P,QH_1)^2$ for non-degenerate
hexagons, would give $C_\varepsilon\le C\varepsilon^{-2}$.
\end{remark}

\section{General kernels}\label{s:general}

As explained in Section~\ref{ss:springs}, a nonlinear spring law $\Phi$
leads to the maximization of
\[
\cI_g(X)=\int_\Omega g\big(\dist(y,X)\big)\,\d y
\]
for a nonincreasing kernel $g$, the Hookean case being $g(s)=1/s$ (up to a
positive factor, which is irrelevant). In this section we explain to what
extent the previous results depend on the specific form of the kernel. The
answer is that the asymptotic results only depend on the behavior of $g$
near the origin: since the relevant length scale is $m^{-1/2}\to0$, a
kernel of the form $g(s)=a/s+g_0(s)$ with $g_0$ regular behaves, at that
scale, like the Hookean one, and the regular part only produces lower order
corrections. As shown in \eqref{e:g-decomposition}, this is precisely the
form of the kernel for spring laws with a finite repulsion at full
compression. On the other hand, the exact lower bound of
Theorem~\ref{t:exact} holds for every nonincreasing kernel, as a consequence
of Fejes T\'oth's theorem on sums of moments.

Throughout this section, $g:(0,\infty)\to\R$ is continuous and
nonincreasing, and we let $\cI_{g,m}(\Omega)$ be the maximum of $\cI_g$
over configurations of $m$ points in $\overline\Omega$, which exists by
Lemma~\ref{l:existence} under the assumptions considered below.

\subsection{The exact bound for general kernels}

\begin{theorem}\label{t:general-exact}
Let $g:(0,\infty)\to\R$ be continuous and nonincreasing with
$\int_0^1g(s)\,s\,\d s<\infty$, and let $\Omega$ be a convex polygon with at
most six sides. Then, for every configuration $X$ of $m$ points in
$\overline\Omega$,
\[
\cI_g(X)\le m\int_{H_{|\Omega|/m}}g(|y|)\,\d y .
\]
\end{theorem}

\begin{proof}
For bounded kernels this is Fejes T\'oth's theorem on sums of moments
\cite{FejesToth_1953}, in the form proved in \cite{Gruber_AM1999}: if
$f:[0,\infty)\to\R$ is nondecreasing, then
\[
\int_\Omega f\big(\dist(y,X)\big)\,\d y\ge m\int_{H_{|\Omega|/m}}f(|y|)\,\d y .
\]
The singular case follows by truncation. For $M>0$ let $g_M:=\min\{g,M\}$,
extended to $0$ by continuity, and $f_M:=M-g_M$, which is
nondecreasing. Since $\Omega$ and the $m$ copies of $H_{|\Omega|/m}$ have
the same total area, the constant $M$ cancels, and Fejes T\'oth's inequality
for $f_M$ gives
\[
\int_\Omega g_M\big(\dist(y,X)\big)\,\d y\le m\int_{H_{|\Omega|/m}}g_M(|y|)\,\d y .
\]
As $M\to\infty$, $g_M\uparrow g$; moreover, on both sides $g_M$ is evaluated
at distances bounded by $\diam(\Omega)$, where $g_M\ge\min\{g(\diam(\Omega)),
M\}$ is bounded from below uniformly for $M\ge g(\diam(\Omega))$. By
monotone convergence we can pass to the limit on both sides, and the
right-hand side is finite because $g(|y|)$ is locally integrable.
\end{proof}

For $g(s)=1/s$ we recover the inequality of Theorem~\ref{t:exact}, since
$\int_{H_t}|y|^{-1}\d y=\Gamma_6t^{1/2}$. The proof via
Proposition~\ref{p:polygon} gives, in addition, the characterization of the
equality case and the stability, which are needed for the asymptotic
analysis.

\subsection{Kernels with a Hookean singularity}
We now consider kernels of the form
\begin{equation}\label{e:hookean-type}
g(s)=\frac{a}{s}+g_0(s),
\qquad a>0,
\qquad |g_0(s)-g_0(t)|\le\ell\,|s-t|\ \ \text{for } s,t\in[0,\diam(\Omega)],
\end{equation}
with $g$ nonincreasing on $(0,\infty)$. By \eqref{e:g-decomposition}, this
includes all spring laws $\Phi\in C^3([0,\infty))$ with $\Phi'(0)<0$ and
$\Phi'(s)/s$ nondecreasing. Such a kernel satisfies the assumptions of
Lemma~\ref{l:existence} with $\alpha=1$; in particular, $g$ is strictly
decreasing on $(0,\sqrt{a/\ell})$, because
$g(s)-g(t)\ge(t-s)\big(\frac{a}{st}-\ell\big)$ for $s<t$.

\begin{theorem}\label{t:general}
Let $\Omega\subset\R^2$ be a bounded open set satisfying $(\Omega_1)$ and
$(\Omega_2)$, let $g$ be as in \eqref{e:hookean-type}, and let $X_m$ be a
maximizer of $\cI_g$ among configurations of $m$ points in
$\overline\Omega$. Then:
\begin{itemize}
\item[(i)] the conclusions of Propositions~\ref{p:covering}, \ref{p:area},
\ref{p:separation}, \ref{p:boundary} and~\ref{p:sides} hold for $m$ large
enough, with constants depending only on $\Omega$, $a$ and $\ell$;
\item[(ii)] as $m\to\infty$,
\[
\cI_{g,m}(\Omega)=a\,\Gamma_6\sqrt{|\Omega|\,m}+O(1);
\]
\item[(iii)] the conclusion of Theorem~\ref{t:crystallization} holds for
$X_m$.
\end{itemize}
\end{theorem}

Before giving the proof, we explain its structure. Dividing by $a$, we may
assume $a=1$, so that $\cI_g=\cI+\cI_{g_0}$, where
$\cI_{g_0}(X):=\int_\Omega g_0(\dist(y,X))\,\d y$. The proofs of
Section~\ref{s:minimizers} use the maximality of $X_m$ only through the
gain and loss estimates of Lemma~\ref{l:gainloss}, which concern
modifications at scale $m^{-1/2}$. At this scale the contribution of $g_0$ is
of lower order: its effect on a cell of area $|V|$ is of order $|V|$, while
the effect of the singular part is of order $|V|^{1/2}$. Once the uniform
distribution of $X_m$ is established, $\cI_{g_0}(X_m)$ is essentially
constant, and $X_m$ turns out to be an almost maximizer of $\cI$, with an
error $O(1)$, which is all that is used in Section~\ref{s:crystal}.

\begin{proof}
We assume $a=1$ and denote by $C,c$ constants depending only on $\Omega$
and $\ell$.

\medskip

\emph{Step 1: gain and loss.} We claim that Lemma~\ref{l:gainloss} holds
for $\cI_g$ in the following form: for every finite $Y\subset\overline\Omega$,
\begin{itemize}
\item[(i')] $0\le\cI_g(Y)-\cI_g(Y\setminus\{x\})\le2\sqrt{\pi|V_x|}+
\ell\diam(\Omega)|V_x|$ for every $x\in Y$ with $\#Y\ge2$;
\item[(ii')] if $z\in\overline\Omega$ and $\dist(z,Y)\ge R$, with $0<R\le
R_0:=\min\{4\diam(\Omega),(\ell\diam(\Omega))^{-1}\}$, then
$\cI_g(Y\cup\{z\})-\cI_g(Y)\ge c_1R/2$;
\item[(iii')] there is $x\in Y$ with
$2\sqrt{\pi|V_x|}+\ell\diam(\Omega)|V_x|\le2\sqrt{\pi|\Omega|/\#Y}+
\ell\diam(\Omega)|\Omega|/\#Y$.
\end{itemize}
For (i'), the integrand $g(\dist(y,Y))-g(\dist(y,Y\setminus\{x\}))$ is
nonnegative because $g$ is nonincreasing, and vanishes outside $V_x$. On
$V_x$ we have $|y-x|\le d':=\dist(y,Y\setminus\{x\})\le\diam(\Omega)$, and we
estimate separately the two parts of the kernel: the singular part is
bounded by $|y-x|^{-1}$ as in Lemma~\ref{l:gainloss}, while
$g_0(|y-x|)-g_0(d')\le\ell(d'-|y-x|)\le\ell\diam(\Omega)$. For (ii'), the
integrand is again nonnegative everywhere; on $B(z,R/4)\cap\Omega$ the
singular part gains at least $8/(3R)$ as in Lemma~\ref{l:gainloss}, while
the regular part loses at most $\ell\diam(\Omega)\le1/R\le 4/(3R)$ by the
choice of $R_0$. Hence the gain is at least
$\frac{4}{3R}c_\Omega\frac{R^2}{16}=\frac{c_1}{2}R$. Finally, (iii')
follows from Proposition~\ref{p:disk}, the Cauchy--Schwarz inequality and
$\sum_x|V_x|=|\Omega|$, as in Lemma~\ref{l:gainloss}(iii).

\medskip

\emph{Step 2: uniform distribution, i.e., (i).} We repeat the proofs of
Section~\ref{s:minimizers} using (i')--(iii') in place of
Lemma~\ref{l:gainloss}. In the proof of Proposition~\ref{p:covering}, the
gain is at least $\frac{c_1}{2}\min\{R_m,R_0\}$ and the loss at most
$2\sqrt{\pi|\Omega|/m}+C/m\le Cm^{-1/2}$; thus
$\min\{R_m,R_0\}\le Cm^{-1/2}$, which gives $R_m\le Cm^{-1/2}$ as soon as
$Cm^{-1/2}<R_0$. In the proof of Proposition~\ref{p:area}, the same
comparison gives $c\,m^{-1/2}\le2\sqrt{\pi|V_i|}+C|V_i|$, and since
$|V_i|\le Cm^{-1}$ by the covering property, we get $\sqrt{|V_i|}\ge
cm^{-1/2}$ for $m$ large. In the proof of Proposition~\ref{p:separation},
the loss $\Delta_j$ acquires the additional term
\[
\int_{V_j}\Big(g_0(|y-x_j|)-g_0\big(\dist(y,X_m\setminus\{x_j\})\big)\Big)\,\d y
\le\ell\int_{V_j}\big(|y-x_i|-|y-x_j|\big)_+\,\d y\le\ell\,s\,|V_j|\le
Cs\,m^{-1},
\]
which is negligible with respect to the singular term $4\pi s$. The proofs
of Propositions~\ref{p:boundary} and~\ref{p:sides} are purely geometric and
only use the previous three propositions.

\medskip

\emph{Step 3: the regular part is almost constant.} For every configuration
$Y$ with covering radius $R_Y:=\sup_{y\in\Omega}\dist(y,Y)$ we have
\begin{equation}\label{e:g0-constant}
\big|\cI_{g_0}(Y)-|\Omega|g_0(0)\big|\le\ell\int_\Omega\dist(y,Y)\,\d y\le\ell|\Omega|R_Y .
\end{equation}
By Step~2, $R_{X_m}\le Cm^{-1/2}$. For the competitor $\overline X$ in the
proof of Theorem~\ref{t:energy} we have $\dist(y,\overline X)\le\rho_H\le
Cm^{-1/2}$ on the hexagons $p+H_{|\Omega|/m}$, $p\in X'$, and
$\dist(y,\overline X)\le\diam(\Omega)$ on the remaining part of $\Omega$,
whose area is $O(m^{-1/2})$; hence $\int_\Omega\dist(y,\overline X)\,\d y\le
Cm^{-1/2}$, and the first inequality in \eqref{e:g0-constant} gives
$\cI_{g_0}(\overline X)\ge|\Omega|g_0(0)-Cm^{-1/2}$.

\medskip

\emph{Step 4: energy asymptotics, i.e., (ii).} By Theorem~\ref{t:energy} and
\eqref{e:g0-constant},
\[
\cI_{g,m}(\Omega)=\cI(X_m)+\cI_{g_0}(X_m)\le\Gamma_6\sqrt{|\Omega|m}+C+
|\Omega|g_0(0)+Cm^{-1/2},
\]
while, by the proof of Theorem~\ref{t:energy} and Step~3,
\[
\cI_{g,m}(\Omega)\ge\cI(\overline X)+\cI_{g_0}(\overline X)\ge
\Gamma_6\sqrt{|\Omega|m}-C+|\Omega|g_0(0)-Cm^{-1/2}.
\]
Since $|\Omega|g_0(0)$ does not depend on $m$, this gives (ii).

\medskip

\emph{Step 5: almost maximality and crystallization, i.e., (iii).} By the
maximality of $X_m$ for $\cI_g$ and Step~3,
\[
\cI(X_m)=\cI_g(X_m)-\cI_{g_0}(X_m)\ge\cI_g(\overline X)-|\Omega|g_0(0)-Cm^{-1/2}
\ge\cI(\overline X)-Cm^{-1/2}\ge\Gamma_6\sqrt{|\Omega|m}-C .
\]
We now go through Section~\ref{s:crystal}. Besides the structural properties
of Step~2, the only property of $X_m$ used there is the lower bound
$\cI(X_m)\ge\Gamma_6\sqrt{|\Omega|m}-C$, which enters
Lemma~\ref{l:sharp-sum} and the chain \eqref{e:hex-chain} (the upper bound
on the contribution of the boundary cells and the upper bounds on $\cI$ in
terms of the cells hold for every configuration). Since we have just proved
this lower bound, all the lemmas of Section~\ref{s:crystal}, and hence
Theorem~\ref{t:crystallization}, hold for $X_m$.
\end{proof}

\section{Stronger singularities}\label{s:alpha}

In this section we consider the homogeneous kernels $g(s)=s^{-\alpha}$,
$0<\alpha<2$, and the functional
\[
\cI_\alpha(X):=\int_\Omega\frac{\d y}{\dist(y,X)^\alpha},
\qquad
\cI_{\alpha,m}(\Omega):=\max\big\{\cI_\alpha(X):\ X\subset\overline\Omega,\ \#X=m\big\},
\]
the maximum being attained by Lemma~\ref{l:existence}. For $1<\alpha<2$ the
repulsion diverges at full compression (Section~\ref{ss:springs}), and in
all cases the scaling of the problem changes. By the same rearrangement
argument as in Proposition~\ref{p:disk}, for every measurable set $E$ and
every $x\in\R^2$
\begin{equation}\label{e:disk-alpha}
\int_E\frac{\d y}{|y-x|^\alpha}\le\int_{B(0,(|E|/\pi)^{1/2})}\frac{\d y}{|y|^\alpha}
=\kappa_\alpha\Big(\frac{|E|}{\pi}\Big)^{1-\alpha/2},
\qquad
\kappa_\alpha:=\frac{2\pi}{2-\alpha}.
\end{equation}
We denote by
\[
\Gamma_{k,\alpha}:=\int_{M_k}\frac{\d y}{|y|^\alpha},
\qquad
\psi_\alpha(k):=\Gamma_{k,\alpha}^{2/\alpha},
\]
the contribution of the regular $k$-gon of unit area and the analogue of
the function $\psi$ of Lemma~\ref{l:psi}; for $\alpha=1$ we recover
$\Gamma_{k,1}=\Gamma_k$ and $\psi_1=\psi$. The main result of this section,
Theorem~\ref{t:alpha} below, states that the conclusions of
Sections~\ref{s:minimizers} and~\ref{s:crystal} hold for $\cI_\alpha$, with
\[
\cI_{\alpha,m}(\Omega)=\Gamma_{6,\alpha}|\Omega|^{1-\alpha/2}m^{\alpha/2}
+O\big(m^{(\alpha-1)/2}\big).
\]
Its proof follows the scheme of Sections~\ref{s:minimizers}
and~\ref{s:crystal}, with the Cauchy--Schwarz inequality replaced by
H\"older's inequality with exponents $2/(2-\alpha)$ and $2/\alpha$. The new
ingredients are the following analogues of Proposition~\ref{p:polygon} and
Lemma~\ref{l:psi}:
\begin{itemize}
    \item[(P1)] $\int_P|y-x|^{-\alpha}\,\d y\le\Gamma_{k,\alpha}|P|^{1-\alpha/2}$
    for every convex $k$-gon $P$ and every $x\in P$, with equality only for
    the regular $k$-gon and its center;
    \item[(P2)] $\psi_\alpha$ is strictly increasing
    and strictly concave on $[3,\infty)$.
\end{itemize}
We prove (P1) and (P2) in Section~\ref{ss:P1P2} (Proposition~\ref{p:polygon-alpha} and
Lemma~\ref{l:psi-alpha}), following the scheme of
Lemmas~\ref{l:sec}--\ref{l:psi} and Proposition~\ref{p:polygon}, and we
prove Theorem~\ref{t:alpha} in Section~\ref{ss:alpha-proof}.

\subsection{The regular polygon inequality for \texorpdfstring{$s^{-\alpha}$}{s\^{}(-alpha)}}\label{ss:P1P2}

Let $T$ be a triangle with a vertex at $x$. Let $h>0$ be the distance from $x$
to the line containing the opposite side, and let $[\theta^-,\theta^+]$ be the
angular interval of $T$, as in Proposition~\ref{p:polygon}. Polar integration gives
\begin{equation}\label{e:sector-alpha}
\int_T\frac{\d y}{|y-x|^\alpha}
=\frac{h^{2-\alpha}}{2-\alpha}
\int_{\theta^-}^{\theta^+}\sec^{2-\alpha}\theta\,\d \theta,
\qquad
|T|=\frac{h^2}{2}\int_{\theta^-}^{\theta^+}\sec^2\theta\,\d \theta.
\end{equation}
Set
\[
L_\alpha(\theta):=\int_0^\theta\sec^{2-\alpha}\tau\,\d \tau,
\qquad
\varphi_\alpha(\theta):=
\frac{L_\alpha(\theta)^{2/\alpha}}
{\tan^{(2-\alpha)/\alpha}\theta},
\qquad 0<\theta<\frac\pi2,
\]
with $\varphi_\alpha(0)=\varphi_\alpha(\pi/2)=0$.  We shall also use the change of variables $s=\tan\theta$:
\begin{equation}\label{e:w}
\int_{\theta^-}^{\theta^+}\sec^{2-\alpha}\theta\,\d \theta
=\int_{\tan\theta^-}^{\tan\theta^+}\frac{\d s}{(1+s^2)^{\alpha/2}}.
\end{equation}

\begin{lemma}\label{l:sec-alpha}
Let $-\pi/2<\theta^-<\theta^+<\pi/2$ and $\beta:=\theta^+-\theta^-$. Then
\[
\frac{\Big(\int_{\theta^-}^{\theta^+}
\sec^{2-\alpha}\theta\,\d \theta\Big)^{2/(2-\alpha)}}
{\int_{\theta^-}^{\theta^+}\sec^2\theta\,\d \theta}
\le
\frac{\big(2L_\alpha(\beta/2)\big)^{2/(2-\alpha)}}
{2\tan(\beta/2)},
\]
with equality if and only if $\theta^-=-\theta^+$.
\end{lemma}

\begin{proof}
Write the interval as $[t-\beta/2,t+\beta/2]$ with
$|t|<\pi/2-\beta/2$, and set
\[
A(t):=\int_{t-\beta/2}^{t+\beta/2}\sec^{2-\alpha}\tau\,\d \tau,\qquad
B(t):=\int_{t-\beta/2}^{t+\beta/2}\sec^2\tau\,\d \tau,\qquad
R(t):=\frac{A(t)^{2/(2-\alpha)}}{B(t)}.
\]
The right-hand side of the claim is $R(0)$. Since $R$ is even, it suffices
to show that $R'(t)<0$ for $t>0$. Since $A,B>0$, this is equivalent to
\begin{equation}\label{e:RA}
\frac{2}{2-\alpha}\,A'(t)\,B(t)<A(t)\,B'(t).
\end{equation}
Let $u:=\tan(t+\beta/2)$ and $v:=\tan(t-\beta/2)$, so that $u>v$, and
$u+v>0$ because $t>0$ (the tangent is odd and strictly increasing on
$(-\pi/2,\pi/2)$). By \eqref{e:w},
\[
A=\int_v^u\frac{\d s}{(1+s^2)^{\alpha/2}},\qquad
B=u-v,\qquad B'=u^2-v^2.
\]
Moreover, since
$\frac{\d}{\d s}(1+s^2)^{(2-\alpha)/2}=(2-\alpha)s(1+s^2)^{-\alpha/2}$,
\[
\begin{aligned}
A'&=\sec^{2-\alpha}(t+\tfrac\beta2)
-\sec^{2-\alpha}(t-\tfrac\beta2)\\
&=(1+u^2)^{(2-\alpha)/2}-(1+v^2)^{(2-\alpha)/2}
=(2-\alpha)\int_v^u\frac{s\,\d s}{(1+s^2)^{\alpha/2}}.
\end{aligned}
\]
Dividing by $u-v>0$, \eqref{e:RA} becomes
\[
2\int_v^u\frac{s\,\d s}{(1+s^2)^{\alpha/2}}
<(u+v)\int_v^u\frac{\d s}{(1+s^2)^{\alpha/2}},
\]
that is, the mean of $s$ on $[v,u]$ with respect to the weight
$(1+s^2)^{-\alpha/2}$ is smaller than the midpoint
$\mu:=\frac{u+v}{2}>0$. Indeed, with $\delta:=\frac{u-v}{2}$,
\[
\begin{aligned}
\int_v^u\frac{s-\mu}{(1+s^2)^{\alpha/2}}\,\d s
&=\int_0^{\delta}\sigma\left[
\frac{1}{(1+(\mu+\sigma)^2)^{\alpha/2}}
-\frac{1}{(1+(\mu-\sigma)^2)^{\alpha/2}}
\right]\d \sigma<0,
\end{aligned}
\]
because $|\mu+\sigma|>|\mu-\sigma|$ for $\sigma>0$, and
$(1+s^2)^{-\alpha/2}$ is even and strictly decreasing in $|s|$.
\end{proof}

Combining Lemma~\ref{l:sec-alpha} with
\eqref{e:sector-alpha}, for a triangle $T$ with apex angle
$\beta\in(0,\pi)$ at $x$ we obtain
\begin{equation}\label{e:triangle-alpha}
\int_T\frac{\d y}{|y-x|^\alpha}
\le\frac{2}{2-\alpha}\,
\frac{L_\alpha(\beta/2)}{\tan^{(2-\alpha)/2}(\beta/2)}
|T|^{1-\alpha/2},
\end{equation}
with equality if and only if $T$ is isosceles with apex $x$.

\begin{lemma}\label{l:conc-alpha}
The function $\varphi_\alpha$ is strictly concave on $[0,\pi/2]$ and
strictly increasing on $[0,\pi/3]$.
\end{lemma}

\begin{proof}
Since $L_\alpha'(\theta)=\cos^{\alpha-2}\theta$, logarithmic
differentiation gives
\[
\frac{\varphi_\alpha'(\theta)}{\varphi_\alpha(\theta)}
=\frac{2}{\alpha}\frac{\cos^{\alpha-2}\theta}{L_\alpha(\theta)}
-\frac{2-\alpha}{\alpha\sin\theta\cos\theta}.
\]
Differentiating again and collecting factors yields
\begin{equation*}
\varphi_\alpha''(\theta)
=\frac{2(2-\alpha)\varphi_\alpha(\theta)}
{\alpha^2\sin^2\theta\cos^2\theta\,L_\alpha(\theta)^2}
\,\big(\sin\theta\cos^{\alpha-1}\theta-L_\alpha(\theta)\big)
\,\big(\sin\theta\cos^{\alpha-1}\theta
-(1-\alpha\sin^2\theta)L_\alpha(\theta)\big).
\end{equation*}
The last two factors have opposite signs. Indeed,
$\frac{\d}{\d \theta}(\sin\theta\cos^{\alpha-1}\theta)
=(1-\alpha\sin^2\theta)L_\alpha'(\theta)$, so
\begin{align*}
\sin\theta\cos^{\alpha-1}\theta-L_\alpha(\theta)
&=-\alpha\int_0^\theta\sin^2\tau\cos^{\alpha-2}\tau\,\d \tau<0,\\
\sin\theta\cos^{\alpha-1}\theta
-(1-\alpha\sin^2\theta)L_\alpha(\theta)
&=2\alpha\int_0^\theta\sin\tau\cos\tau\,L_\alpha(\tau)\,\d \tau>0.
\end{align*}
Hence $\varphi_\alpha''<0$ on $(0,\pi/2)$, and continuity at the
endpoints gives strict concavity on $[0,\pi/2]$.

The formula for $\varphi_\alpha'/\varphi_\alpha$ also shows that
$\varphi_\alpha'(\theta)>0$ exactly when
\[
\frac{L_\alpha(\theta)}{\sin\theta\cos^{\alpha-1}\theta}
=\int_0^1\left(\frac{1+\tan^2\theta}
{1+t^2\tan^2\theta}\right)^{\alpha/2}\d t
<\frac{2}{2-\alpha}.
\]
The integral is increasing in $\theta$, so it suffices to check the
inequality at $\theta=\pi/3$. Strict Jensen inequality gives
\[
\int_0^1\left(\frac4{1+3t^2}\right)^{\alpha/2}\d t
<\left(\frac{4\pi}{3\sqrt3}\right)^{\alpha/2}
<e^{\alpha/2}\le\frac1{1-\alpha/2}=\frac2{2-\alpha},
\]
where we used $4\pi/(3\sqrt3)<e$ and
$-\log(1-z)\ge z$ for $0<z<1$.
\end{proof}

The regular $k$-gon of unit area is the union of $k$ isosceles triangles
with apex at its center, apex angle $2\pi/k$, and height $h$ satisfying
$kh^2\tan(\pi/k)=1$. Thus \eqref{e:sector-alpha} gives
\begin{equation}\label{e:gamma-alpha}
\Gamma_{k,\alpha}=\frac{2k}{2-\alpha}\,
\frac{L_\alpha(\pi/k)}{\big(k\tan(\pi/k)\big)^{(2-\alpha)/2}},
\qquad
\Gamma_{k,\alpha}^{2/\alpha}
=\left(\frac{2}{2-\alpha}\right)^{2/\alpha}
 k\,\varphi_\alpha(\pi/k).
\end{equation}

\begin{lemma}\label{l:psi-alpha}
The function $\psi_\alpha(k)=\Gamma_{k,\alpha}^{2/\alpha}$, extended to real
$k\ge3$ by \eqref{e:gamma-alpha}, is strictly increasing and strictly
concave. In particular, (P2) holds.
\end{lemma}

\begin{proof}
Differentiating \eqref{e:gamma-alpha} gives
\begin{align*}
\frac{\d}{\d k}\Gamma_{k,\alpha}^{2/\alpha}
&=\left(\frac{2}{2-\alpha}\right)^{2/\alpha}
\left[\varphi_\alpha\left(\frac\pi k\right)
-\frac\pi k\varphi_\alpha'\left(\frac\pi k\right)\right]>0,\\
\frac{\d^2}{\d k^2}\Gamma_{k,\alpha}^{2/\alpha}
&=\left(\frac{2}{2-\alpha}\right)^{2/\alpha}
\frac{\pi^2}{k^3}\varphi_\alpha''\left(\frac\pi k\right)<0.
\end{align*}
Both inequalities follow from the strict concavity of $\varphi_\alpha$
(Lemma~\ref{l:conc-alpha}) and $\varphi_\alpha(0)=0$.
\end{proof}

\begin{proposition}\label{p:polygon-alpha}
\
\begin{itemize}
     \item[(i)] Let $P\subset\R^2$ be a convex $k$-gon, $k\ge3$,
    and let $x\in P$. Then
    \[
    \int_P\frac{\d y}{|y-x|^\alpha}
    \le\Gamma_{k,\alpha}|P|^{1-\alpha/2},
    \]
    with equality if and only if $P$ is a regular $k$-gon and $x$ its center.
    \item[(ii)] \textup{(Stability)} Let $0<\rho<R$ and let $(P_n)$ be convex
    $k$-gons satisfying $|P_n|=1$ and
    $B(0,\rho)\subset P_n\subset B(0,R)$. If
    $\int_{P_n}|y|^{-\alpha}\,\d y\to\Gamma_{k,\alpha}$, then
    $\inf_{Q\in SO(2)}\dH(P_n,QM_k)\to0$.
\end{itemize}
\end{proposition}

\begin{proof}
(i) Decompose $P$ into triangles $T_1,\ldots,T_k$ with apex $x$,
as in Proposition~\ref{p:polygon}, and denote their apex angles by
$\beta_1,\ldots,\beta_k$. By \eqref{e:angles}, $\sum_i\beta_i\le2\pi$. Applying
\eqref{e:triangle-alpha}, H\"older's inequality with exponents
$2/\alpha$ and $2/(2-\alpha)$, and Jensen's inequality gives
\begin{align*}
\int_P\frac{\d y}{|y-x|^\alpha}
&\le\frac{2}{2-\alpha}\sum_{i=1}^k
\frac{L_\alpha(\beta_i/2)}{\tan^{(2-\alpha)/2}(\beta_i/2)}
|T_i|^{1-\alpha/2}\\
&\le\frac{2}{2-\alpha}
\left(\sum_{i=1}^k\varphi_\alpha\left(\frac{\beta_i}{2}\right)\right)^{\alpha/2}
|P|^{1-\alpha/2}\\
&\le\frac{2}{2-\alpha}
\left[k\,\varphi_\alpha\left(\frac{1}{2k}\sum_{i=1}^k\beta_i\right)\right]^{\alpha/2}
|P|^{1-\alpha/2}\\
&\le\frac{2}{2-\alpha}
\left[k\,\varphi_\alpha\left(\frac\pi k\right)\right]^{\alpha/2}
|P|^{1-\alpha/2}
=\Gamma_{k,\alpha}|P|^{1-\alpha/2}.
\end{align*}
For the last inequality we used the strict increase of $\varphi_\alpha$
on $[0,\pi/3]$, since $\frac{1}{2k}\sum_i\beta_i\le\pi/k\le\pi/3$.
Equality forces $\sum_i\beta_i=2\pi$ and, by strict concavity,
$\beta_i=2\pi/k$ for every $i$. Thus $x$ is interior to $P$, and
equality in \eqref{e:triangle-alpha} makes every $T_i$ isosceles.
Finally, equality in H\"older, with all the angles equal, forces
$|T_1|=\dots=|T_k|$; hence their heights are equal and $P$ is regular
with center $x$. The converse is immediate.

(ii) The inner and outer ball bounds make $(P_n)$ precompact in the
Hausdorff topology. Any convergent subsequence has a convex polygonal
limit $P$ with at most $k$ sides and $|P|=1$. Since $\alpha<2$,
$|y|^{-\alpha}\mathbf 1_{B(0,R)}$ is integrable, and dominated
convergence gives $\int_P|y|^{-\alpha}\,\d y=\Gamma_{k,\alpha}$.
The inequality in (i), together with the strict increase of
$\Gamma_{j,\alpha}$ in $j$, excludes a limit with fewer than $k$ sides.
Its equality case gives $P=QM_k$ for some $Q\in SO(2)$.
Every convergent subsequence has such a limit, proving the claim.
\end{proof}
The inequality in (P1) could also be derived from Fejes T\'oth's
moment lemma by truncation, as in Theorem~\ref{t:general-exact}; the argument above
additionally gives the equality case and stability needed in the proof of Theorem~\ref{t:alpha}.

\subsection{Minimizers for the kernels \texorpdfstring{$s^{-\alpha}$}{s\^{}(-alpha)}}\label{ss:alpha-proof}

We keep the notation of Sections~\ref{s:minimizers} and~\ref{s:crystal},
with $X_m=\{x_1,\dots,x_m\}$ a maximizer of $\cI_{\alpha,m}(\Omega)$ and
$V_1,\dots,V_m$ its Voronoi cells. For $i\in\mathcal H_m$ we set, as in
Section~\ref{s:crystal}, $a_i:=|V_i|/(|\Omega|/m)$ and
$P_i:=(V_i-x_i)/|V_i|^{1/2}$.

\begin{theorem}\label{t:alpha}
Let $0<\alpha<2$, let $\Omega\subset\R^2$ be a bounded open set satisfying
$(\Omega_1)$ and $(\Omega_2)$, and let $X_m$ be a maximizer of
$\cI_{\alpha,m}(\Omega)$. Then:
\begin{itemize}
\item[(i)] the conclusions of Propositions~\ref{p:covering}, \ref{p:area},
\ref{p:separation}, \ref{p:boundary} and~\ref{p:sides} hold for $X_m$, with
constants depending only on $\Omega$ and $\alpha$;
\item[(ii)] as $m\to\infty$,
\[
\cI_{\alpha,m}(\Omega)=\Gamma_{6,\alpha}|\Omega|^{1-\alpha/2}m^{\alpha/2}
+O\big(m^{(\alpha-1)/2}\big);
\]
\item[(iii)] the conclusion of Theorem~\ref{t:crystallization} holds for
$X_m$.
\end{itemize}
\end{theorem}

Note that the error in (ii) is of the order of the contribution of the
$O(\sqrt m)$ cells of a boundary layer, each of which contributes
$O(m^{\alpha/2-1})$ by \eqref{e:disk-alpha} and
Proposition~\ref{p:area}. As in Section~\ref{s:crystal}, this is also the
reason why the number of defects in (iii) is $O(\sqrt m)$.

\begin{proof}
Throughout the proof, $C$ and $c$ denote positive constants depending only
on $\Omega$ and $\alpha$, and we set $\beta:=1-\alpha/2\in(0,1)$.

\medskip

\emph{Step 1: gain and loss.} Lemma~\ref{l:gainloss} holds for
$\cI_\alpha$ in the following form: for every finite
$Y\subset\overline\Omega$,
\begin{itemize}
\item[(i$_\alpha$)] $0\le\cI_\alpha(Y)-\cI_\alpha(Y\setminus\{x\})\le
\int_{V_x}|y-x|^{-\alpha}\d y\le\kappa_\alpha(|V_x|/\pi)^{\beta}$ for every
$x\in Y$;
\item[(ii$_\alpha$)] if $z\in\overline\Omega$ and $\dist(z,Y)\ge R$, with
$0<R\le4\diam(\Omega)$, then $\cI_\alpha(Y\cup\{z\})-\cI_\alpha(Y)\ge
c_\alpha R^{2-\alpha}$, with $c_\alpha:=4^{\alpha-2}(1-3^{-\alpha})c_\Omega$;
\item[(iii$_\alpha$)] there is $x\in Y$ with
$\int_{V_x}|y-x|^{-\alpha}\d y\le\kappa_\alpha\big(|\Omega|/(\pi\#Y)\big)^{\beta}$.
\end{itemize}
The proof of (i$_\alpha$) is the same as that of Lemma~\ref{l:gainloss}(i),
with \eqref{e:disk-alpha} in place of Proposition~\ref{p:disk}. For
(ii$_\alpha$), for $y\in B(z,R/4)\cap\Omega$ we have
$\dist(y,Y\cup\{z\})^{-\alpha}>(4/R)^\alpha$ and
$\dist(y,Y)^{-\alpha}\le(4/(3R))^\alpha$, so that by $(\Omega_1)$ the gain
is at least $(4/R)^\alpha(1-3^{-\alpha})c_\Omega R^2/16=c_\alpha
R^{2-\alpha}$. For (iii$_\alpha$), by \eqref{e:disk-alpha} and H\"older's
inequality,
$\sum_{x\in Y}|V_x|^{\beta}\le(\#Y)^{1-\beta}|\Omega|^{\beta}$, and the
minimum does not exceed the average.

\medskip

\emph{Step 2: uniform distribution, i.e., (i).} We repeat the proofs of
Section~\ref{s:minimizers}. In the proof of Proposition~\ref{p:covering},
the comparison of the gain (ii$_\alpha$) with the loss (iii$_\alpha$) gives
$c_\alpha R_m^{2-\alpha}\le\kappa_\alpha(|\Omega|/(\pi m))^{\beta}$, that is,
$R_m\le C_1m^{-1/2}$. In the proof of Proposition~\ref{p:area}, it gives
$c_\alpha(\rho m^{-1/2})^{2-\alpha}\le\kappa_\alpha(|V_i|/\pi)^{\beta}$,
that is, $|V_i|\ge c_Am^{-1}$, while $|V_i|\le C_Am^{-1}$ follows from the
covering property. The upper bound in Proposition~\ref{p:separation} holds
for every configuration. For the lower bound, let $s:=|x_i-x_j|$ and
$R:=C_1m^{-1/2}$, and assume $2s<R$. As in the proof of
Proposition~\ref{p:separation}, with $x_j=0$ and $x_i=se_1$,
\[
\Delta_j:=\cI_\alpha(X_m)-\cI_\alpha(X_m\setminus\{x_j\})
\le\int_{B(0,R)}\Big(\frac{1}{|y|^\alpha}-\frac{1}{|y-se_1|^\alpha}\Big)_+\d y .
\]
On $B(0,2s)$ we bound the integrand by $|y|^{-\alpha}$, whose integral is
$\kappa_\alpha(2s)^{2-\alpha}$. For $2s\le|y|<R$ and $t\in[0,1]$ we have
$|y-tse_1|\ge|y|/2$, hence
\[
\Big|\frac{1}{|y|^\alpha}-\frac{1}{|y-se_1|^\alpha}\Big|
\le\int_0^1\frac{\alpha s}{|y-tse_1|^{\alpha+1}}\,\d t
\le\frac{2^{\alpha+1}\alpha s}{|y|^{\alpha+1}} .
\]
Integrating in polar coordinates and writing $s=\varepsilon m^{-1/2}$ and
$|y|=\tau m^{-1/2}$, we obtain
\[
\Delta_j\le m^{-\beta}\,\omega(\varepsilon),
\qquad
\omega(\varepsilon):=\kappa_\alpha(2\varepsilon)^{2-\alpha}
+2^{\alpha+2}\pi\alpha\int_{2\varepsilon}^{C_1}\frac{\varepsilon}{\tau^{\alpha}}\,\d\tau .
\]
Since $\varepsilon\tau^{-\alpha}\mathbf 1_{\{\tau\ge2\varepsilon\}}\le
\tau^{1-\alpha}/2$, which is integrable on $(0,C_1)$ because $\alpha<2$,
dominated convergence shows that $\omega(\varepsilon)\to0$ as
$\varepsilon\to0$. On the other hand, the gain argument in the proof of
Proposition~\ref{p:separation}, with (ii$_\alpha$) in place of
Lemma~\ref{l:gainloss}(ii), gives $\Delta_j\ge c_\alpha\rho^{2-\alpha}m^{-\beta}$.
Hence $\omega(\varepsilon)\ge c_\alpha\rho^{2-\alpha}$, which fails for
$\varepsilon$ smaller than a constant $c_S>0$, and $s\ge c_Sm^{-1/2}$.
Finally, the proofs of Propositions~\ref{p:boundary} and~\ref{p:sides} are
purely geometric and only use the previous three propositions.

\medskip

\emph{Step 3: the analogue of Lemma~\ref{l:jensen}.} We claim that
\begin{equation}\label{e:jensen-alpha}
\sum_{i\in\mathcal G_m}\psi_\alpha(k_i)\le m\,\psi_\alpha(6)+C\sqrt m .
\end{equation}
The proof is the same as that of Lemma~\ref{l:jensen}, using (P2) in place
of Lemma~\ref{l:psi}; for the finitely many small values of $m$ we use
that, by \eqref{e:disk-alpha}, $\psi_\alpha(k)\le
(\kappa_\alpha\pi^{-\beta})^{2/\alpha}$ for every $k$.

\medskip

\emph{Step 4: energy asymptotics, i.e., (ii).} For the interior cells,
Proposition~\ref{p:polygon-alpha}, H\"older's inequality and
\eqref{e:jensen-alpha} give
\begin{align*}
\sum_{i\in\mathcal G_m}\int_{V_i}\frac{\d y}{|y-x_i|^\alpha}
&\le\sum_{i\in\mathcal G_m}\Gamma_{k_i,\alpha}|V_i|^{\beta}
\le\Big(\sum_{i\in\mathcal G_m}\psi_\alpha(k_i)\Big)^{\alpha/2}
\Big(\sum_{i\in\mathcal G_m}|V_i|\Big)^{\beta}\\
&\le\big(m\,\psi_\alpha(6)+C\sqrt m\big)^{\alpha/2}|\Omega|^{\beta}
\le\Gamma_{6,\alpha}|\Omega|^{\beta}m^{\alpha/2}\Big(1+\frac{C}{\sqrt m}\Big),
\end{align*}
where we used $\psi_\alpha(6)^{\alpha/2}=\Gamma_{6,\alpha}$ and
$(1+t)^{\alpha/2}\le1+t$ for $t\ge0$. By \eqref{e:disk-alpha},
Proposition~\ref{p:area} and Proposition~\ref{p:boundary}, the boundary
cells contribute at most $Cb_m\,m^{-\beta}\le Cm^{(\alpha-1)/2}$. This gives
the upper bound in (ii). For the lower bound we use the competitor
$\overline X$ of the proof of Theorem~\ref{t:energy}: since
$\int_{H_t}|y|^{-\alpha}\d y=\Gamma_{6,\alpha}t^{\beta}$ for every $t>0$
by scaling,
\[
\cI_{\alpha,m}(\Omega)\ge\cI_\alpha(\overline X)
\ge\#X'\,\Gamma_{6,\alpha}\Big(\frac{|\Omega|}{m}\Big)^{\beta}
\ge(m-C\sqrt m)\,\Gamma_{6,\alpha}\Big(\frac{|\Omega|}{m}\Big)^{\beta}
=\Gamma_{6,\alpha}|\Omega|^{\beta}m^{\alpha/2}-Cm^{(\alpha-1)/2}.
\]

\medskip

\emph{Step 5: crystallization, i.e., (iii).} We go through
Section~\ref{s:crystal}, with the following changes. Set
$\varepsilon_m:=m^{(\alpha-1)/2}$, the order of the error in (ii), and
note that $\varepsilon_m=\sqrt m\cdot m^{-\beta}$, where $m^{-\beta}$ is the
order of the contribution of a single cell.

\noindent\emph{Lemma~\ref{l:sharp-sum}.} By (ii) and the bound on the
boundary cells,
\[
\Gamma_{6,\alpha}|\Omega|^\beta m^{\alpha/2}-C\varepsilon_m
\le|\Omega|^\beta\Big(\sum_{i\in\mathcal G_m}\psi_\alpha(k_i)\Big)^{\alpha/2},
\]
whence, raising to the power $2/\alpha>1$ and using Bernoulli's inequality,
\[
\sum_{i\in\mathcal G_m}\psi_\alpha(k_i)\ge m\,\psi_\alpha(6)\big(1-Cm^{-1/2}\big)^{2/\alpha}
\ge m\,\psi_\alpha(6)-C\sqrt m .
\]

\noindent\emph{Lemmas~\ref{l:maxsides} and~\ref{l:nonhex}} hold verbatim,
with $\psi_\alpha$ in place of $\psi$.

\noindent\emph{Lemma~\ref{l:hexarea}.} The cells not in $\mathcal H_m$ are
$O(\sqrt m)$, so their total area is $O(m^{-1/2})$ and, by
\eqref{e:disk-alpha}, their contribution to $\cI_\alpha(X_m)$ is
$O(\varepsilon_m)$. Hence, by (ii), Proposition~\ref{p:polygon-alpha} and
H\"older's inequality,
\begin{equation}\label{e:hex-chain-alpha}
\begin{split}
\Gamma_{6,\alpha}|\Omega|^\beta m^{\alpha/2}-C\varepsilon_m
&\le\sum_{i\in\mathcal H_m}\int_{V_i}\frac{\d y}{|y-x_i|^\alpha}
  \le\Gamma_{6,\alpha}\sum_{i\in\mathcal H_m}|V_i|^{\beta}\\
&\le\Gamma_{6,\alpha}(\#\mathcal H_m)^{\alpha/2}
  \Big(\sum_{i\in\mathcal H_m}|V_i|\Big)^{\beta}
  \le\Gamma_{6,\alpha}|\Omega|^\beta m^{\alpha/2}.
\end{split}
\end{equation}
Dividing by $\Gamma_{6,\alpha}(|\Omega|/m)^\beta$ we obtain
$\sum_{\mathcal H_m}a_i^\beta\ge m-C\sqrt m$. Since $c\le a_i\le C$ and
$t\mapsto t^\beta$ is strictly concave, for every $\eta>0$ there is
$\delta_\eta>0$ such that $t^\beta\le1+\beta(t-1)-\delta_\eta$ for every
$t\in[c,C]$ with $|t-1|>\eta$. Summing over $\mathcal H_m$, and using
$\#\mathcal H_m\le m$ and $\sum_{\mathcal H_m}a_i\le m$, we get,
with $N_\eta:=\#\{i\in\mathcal H_m:\ |a_i-1|>\eta\}$,
\[
m-C\sqrt m\le\sum_{i\in\mathcal H_m}a_i^\beta
\le(1-\beta)\#\mathcal H_m+\beta\sum_{i\in\mathcal H_m}a_i
-\delta_\eta N_\eta
\le m-\delta_\eta N_\eta,
\]
so that $N_\eta\le C\sqrt m/\delta_\eta$.

\noindent\emph{Lemma~\ref{l:deficit}.} With
$D_i:=\Gamma_{6,\alpha}|V_i|^\beta-\int_{V_i}|y-x_i|^{-\alpha}\d y\ge0$,
\eqref{e:hex-chain-alpha} gives $\sum_{\mathcal H_m}D_i\le C\varepsilon_m$.
Since $|V_i|^\beta\ge cm^{-\beta}$, the number of indices with
$D_i>\delta\Gamma_{6,\alpha}|V_i|^\beta$ is at most
$C\varepsilon_m m^{\beta}/\delta=C\sqrt m/\delta$.

\noindent\emph{Lemmas~\ref{l:normalized}--\ref{l:rescale}.} The change of
variables $y=x_i+|V_i|^{1/2}z$ gives
$D_i/(\Gamma_{6,\alpha}|V_i|^\beta)
=1-\Gamma_{6,\alpha}^{-1}\int_{P_i}|z|^{-\alpha}\d z$,
the bounds $B(0,r)\subset P_i\subset B(0,R)$ are proved as in
Lemma~\ref{l:normalized}, and Proposition~\ref{p:polygon-alpha}(ii)
replaces Proposition~\ref{p:polygon}(ii) in Lemma~\ref{l:qstab}. The
proofs of Lemmas~\ref{l:shape} and~\ref{l:rescale} and of
Theorem~\ref{t:crystallization} then apply without changes.
\end{proof}

\noindent\textbf{Acknowlegments. } This project has received funding from the 
European Research Council (ERC) under the European Union's Horizion 2020
research and innovation program (grant agreement GEOSUB, No. 945655).

\end{document}